\documentclass[a4paper]{article}

\usepackage{a4wide}
    \usepackage[T1]{fontenc}
    \usepackage[english]{babel}
    \usepackage{lmodern}
    \usepackage{algorithm}
    \usepackage{algpseudocode}
    \usepackage{amsmath,amssymb,amsthm}
    \usepackage{tikz}
    \usepackage{graphicx}
    \usepackage{caption}
    \usepackage{subcaption}
    \usepackage{xcolor}
    \usepackage{cite}
    \usepackage{hyperref}
    \usepackage{booktabs}
    \hypersetup{
    colorlinks=true,
    linkcolor=red,      % Internal links (sections, pages, \ref)
    citecolor=red,      % Citations (\cite)
    filecolor=red,      % Local file links
    urlcolor=red        % Web URLs (\href, \url)
}
    \usepackage[autostyle,italian=guillemets]{csquotes}
    \usepackage{fancyhdr}
    \usepackage{mathtools}
    \usepackage{authblk}

    \newtheorem{theorem}{Theorem}[section]
    \newtheorem{proposition}[theorem]{Proposition}
    \newtheorem{lemma}[theorem]{Lemma}
    
    \theoremstyle{definition}

    \theoremstyle{plain}
    \newtheorem{remark}[theorem]{Remark}

    \title{Structure-preserving schemes for Fokker-Planck equations with superlinear drift: relaxation to equilibrium and condensation}
    \author[1]{Horacio Tettamanti}
    \author[1,2]{Giuseppe Toscani}
    \author[1]{Mattia Zanella}
    \affil[1]{Department of Mathematics, University of Pavia, Italy}
    \affil[2]{IMATI ”E. Magenes”, National Research Council (CNR), Pavia, Italy}
    
    \date{}
    
\begin{document}

    \maketitle
    \begin{abstract}
        In this work, we focus on the construction of structure-preserving methods for superlinear Fokker--Planck models describing the evolution of particles that do not obey the exclusion principle. Particular attention is devoted to the loss of regularity of the equilibrium profiles and associated numerical challenges. Starting from a microscopic description based on interacting stochastic particles, we formally derive the corresponding mean-field equation and investigate its analytical properties, including its entropy structure and long-time behavior. In particular, we establish exponential convergence towards the Bose--Einstein equilibrium for a linearized version of the model under suitable weighted Poincaré inequalities. Hence, we develop a structure-preserving methods that are designed to preserve fundamental properties like non-negativity, stationary states, and entropy dissipation. To address regimes in which the equilibrium distribution becomes singular, we further introduce a hybrid approach that couples the microscopic particle dynamics with the macroscopic numerical discretisation through a suitable surrogate distribution in the nonlinear drift. Numerical experiments in one and two spatial dimensions illustrate the effectiveness of the proposed methods in both sub and supercritical regimes, highlighting their ability to reproduce regular and singular asymptotic behaviors and accurately approximate the corresponding equilibrium distributions.
    \end{abstract}

    \section{Introduction}

    In 1994, Kaniadakis and Quarati introduced a correction to the classical Fokker-Planck equation to mimic a system of indistinguishable quantum particles \cite{KQ}. For this class of particles, the presence of a like particle in the velocity range $dv$ increases the probability that another particle will enter that range. The designed method takes into account that the presence of $f(v,t)dv$ particles per unit volume increases this probability by a factor that is proportional to $f(v,t)$ itself. This idea imposes a change in the drift term of the Fokker-Planck equation, which becomes nonlinear, and the full equation admits formally a steady state in the form of the Bose-Einstein statistics. This model has been further studied and generalized in \cite{BAGT,CHR,FLST} and in \cite{CDTZ,TZ}, its connections with nonlinear conservation equations with viscosity have been explored in \cite{BL,Guidolin,Guido2}. 
    
    In this work, we will consider the following family of nonlinear Fokker-Planck equations
    \begin{equation}
    \label{eq:FP}
    \frac{\partial}{\partial t} f(v,t)
    =
    \nabla_v \cdot
    \left[
    v\left(1+f^{\alpha}(v,t)\right)f(v,t)
    + \sigma^2 \,
    \nabla_v f(v,t)
    \right],\qquad v \in \mathbb R^d,
    \end{equation}
    where the dimension $d \ge 1$, $\alpha>0$ is a fixed parameter tuning the
    nonlinearity degree and $\sigma^2>0$ is the diffusion coefficient. Formally, the steady states of \eqref{eq:FP} are Bose-Einstein statistics 
    \begin{equation}
    \label{eq:bose-einstein}
    f_\infty(v)
    =
    \dfrac{1}{\left[\exp\left(\alpha\left(\frac{|v|^2}{2\sigma^2}+\lambda\right)\right)-1\right]^{1/\alpha}},
    \end{equation}
for which a critical mass exists in the regime $\lambda=0$ and $\alpha>\frac{2}{d}$. It has been
shown in~\cite{T} that, in the three-dimensional setting, there exists a critical mass $m_c>0$ separating two qualitatively different regimes: solutions remain regular for $m\leq m_c$, whereas for $m>m_c$ they lose regularity in finite time.  In \cite{LS}, the authors investigate a class of these nonlinear kinetic Fokker--Planck equations by means of a linearized equation  around the stationary distribution. Employing hypocoercivity techniques, together with suitable weighted Poincaré inequalities, they establish the global existence and uniqueness of classical solutions for initial data sufficiently close to equilibrium.

    From a numerical perspective, the construction of structure-preserving schemes for Fokker-Planck-type equations has been analyzed in several works starting from the seminal approach of Chang-Cooper in the linear case \cite{BD,CC,Larsen,SG}. Their extension in the nonlocal and nonlinear case is more challenging since often an analytical expression of the equilibrium distribution is unknown or may develop singularities in finite-time, see e.g. \cite{BCF,PZ}, making it difficult to design
     methods that preserve the fundamental structural properties of the model. A vast literature is devoted to the Gross-Pitaevskii equation, which governs the dynamics of the macroscopic condensate wave function \cite{BC,BMP}. At the kinetic level, spectral methods for the quantum Boltzmann-Nordheim equation, capable of capturing the formation of Bose-Einstein condensates, have been proposed in \cite{MR}. In contrast, the literature on numerical methods for nonlinear Fokker-Planck equations with superlinear drifts has remained limited. We mention in this direction the paper \cite{CHW}, in which the authors proposed, in dimension $d=1$, a numerical method based on the evolution of the inverse cumulative distribution function. 
    
    %This approach successfully captures the onset of condensation and the subsequent evolution of the solution. However, the method does not provide an explicit characterization of the asymptotic equilibrium profile. Furthermore, the numerical scheme is formulated in one spatial dimension, while its extension to higher-dimensional settings is restricted to isotropic initial data, for which the multidimensional problem can be reduced to an equivalent one-dimensional formulation. Consequently, the construction of structure-preserving numerical methods for genuinely multidimensional solutions remains largely open. Furthermore, we note that bosonic dynamics has been extensively investigated in the literature through the Gross-Pitaevskii equation. 
    %Unlike the Kaniadakis-Quarati model, which describes the evolution of a particle distribution, the Gross-Pitaevskii equation governs the dynamics of the macroscopic condensate wave function, capturing coherent phenomena such as collective oscillations, interference, and quantized vortices.  For further details on this approach and its related numerical methods, we refer the reader to \cite{BC,BMP}.

    The main contributions of the present work are threefold. First, we establish
    a connection between a system of interacting particles and the nonlinear Fokker-Planck equations \eqref{eq:FP} and we investigate its trend to equilibrium. Hence, we introduce a structure-preserving numerical scheme based on the Chang-Cooper-type approximation of the flux~\cite{CC,PZ}.
    The proposed discretization accurately captures the asymptotic equilibrium while preserving the main structural properties of the continuous model, including non-negativity, the steady state, and entropy dissipation.
    Finally, we combine the particle and continuum descriptions within a hybrid
    framework. In this approach, the grid-based numerical solution determines the
    nonlinear drift of the particle system, while the particle dynamics provide
    the surrogate distribution required by the numerical scheme. This bidirectional coupling allows the two descriptions to be evolved
    simultaneously and provides a numerical framework for describing the dynamics
    of the model of interest across the different regimes considered in this work.

    The rest of the manuscript is organized as follows. In Section \ref{sect:interacting}, we introduce the nonlinear Fokker–Planck model and discuss its main analytical properties, with particular emphasis on the characterization of equilibrium states and condensation phenomena. In Section \ref{sect:entropy}, we present the large-time behaviour of the model and the dissipation of relevant entropy functionals. In Section \ref{sect:Numerical-Scheme} is devoted to the construction of the numerical scheme. Finally, Section 5 concludes the manuscript with a discussion of the main findings and possible future developments.

    \section{Interacting particle systems with superlinear drift}\label{sect:interacting}

    We consider a system of interacting particles $\{V_i\}_{i=1}^N$ whose evolution is governed by the system of stochastic differential
    equations
    \begin{equation}\label{eq:SDE}
        dV_i(t)
        =
        -V_i(t)
        \left(
            1+
            \left[
                f_{\varepsilon}^{N}
                \bigl(V_i,t\bigr)
            \right]^{\alpha}
        \right)dt
        +
        \sqrt{2\sigma^2}\,dW_i(t),
        \qquad i=1,\ldots,N,
    \end{equation}
    where \(\{W_i\}_{i=1}^N\) are independent standard Brownian motions, $\sigma^2>0$ and $\alpha>0$. In \eqref{eq:SDE} we have indicated with $f_\varepsilon^N(\cdot,t)$ a mollification of the empirical density
    \begin{equation}\label{eq:empirical_density}
        f^N(v,t)
        :=
        \frac{1}{N}
        \sum_{j=1}^N
        \delta(v-V_j(t))
    \end{equation}
    and therefore
    \begin{equation}\label{eq:moll-density}
        f_{\varepsilon}^{N}(v,t)
        :=
        \left(\psi_{\varepsilon}*f^N\right)(v,t)
        =
        \frac{1}{N}
        \sum_{j=1}^N
        \psi_{\varepsilon}\bigl(v-V_j(t)\bigr),
    \end{equation}
    being
    \begin{equation*}
        \psi_{\varepsilon}(v)
        :=
        \frac{1}{\varepsilon}
        \psi\left(\frac{v}{\varepsilon}\right),
    \end{equation*}
    and \(\psi:\mathbb{R}^d\to[0,\infty)\) is a smooth, even and compactly supported probability kernel
    such that
    \[
        \int_{\mathbb{R}^d}\psi(v)\,dv=1.
    \]
    Classical examples are provided by the Gaussian mollifier
    \[
    \psi_\varepsilon(y) = \dfrac{1}{(2\pi\varepsilon)^{d/2}}\exp\left\{-\dfrac{|y|^2}{2\varepsilon}\right\},
    \]
    or the piecewise-constant kernel
    \[
    \psi_{\varepsilon}(y) = \dfrac{1}{\varepsilon^d}\chi(y \in B_\varepsilon),
    \]
    being $\chi(\cdot)$ the indicator function and $B_\varepsilon$ the $d-$dimensional hypercube with bin width $\varepsilon>0$. 
    As illustrated in \cite{CCP} we have that $f_\varepsilon^N(v,t) \overset{*}{\rightharpoonup} \mu^N(v,t) \in \mathcal P(\mathbb R^d)$, where $\mu^N$ is the empirical density defined in \eqref{eq:empirical_density}.
    The distinctive feature of this particle system is the nonlinear drift, whose intensity depends on the mollified empirical density evaluated at the position of each particle. Consequently, the particles interact indirectly through the collective density field generated by the entire system. 

    %\subsection{Well-Posedness of the Regularized Particle System}

    %In this section we prove the well-posedness of the regularized particle system given by Equation~\ref{eq:SDE}. To this end we consider the following lemma:

    %\begin{lemma}
    %For every fixed \(N\in\mathbb N\),
    %\(\varepsilon>0\), the particle system \eqref{eq:SDE}, with the mollified
    %empirical density defined in \eqref{eq:moll-density}, admits a unique
    %global strong solution.
    %\end{lemma}

    %\begin{proof}
    %For \(X=(x_1,\ldots,x_N)\in\mathbb R^N\), define
    %\[
    %    f_i^\varepsilon(X)
    %    :=
    %    \frac1N\sum_{j=1}^N K_\varepsilon(x_i-x_j),
    %\]
    %so that the drift is given componentwise by
    %\[
    %   b_i^\varepsilon(X)
    %    =
    %    -x_i\left(1+\left[f_i^\varepsilon(X)\right]^\alpha\right.
    %\]
    %Since \(K_\varepsilon\) is smooth and bounded, the map
    %\(X\mapsto\rho_i^\varepsilon(X)\) is smooth and satisfies
    %\[
    %    0\leq f_i^\varepsilon(X)\leq \|K_\varepsilon\|_{L^\infty}=\varepsilon^{-1}\|K\|_{L^\infty}.
    %\]
    %Hence \(b^\varepsilon\) is locally Lipschitz on \(\mathbb R^N\). Moreover,
    %\[
    %    |b_i^\varepsilon(X)|
    %    \leq
    %    \left[
    %        1+
    %        \left(            \varepsilon^{-1}\|K\|_{L^\infty}
      %      \right)^\alpha
      %  \right]|x_i|,
    %\]
    %and therefore the drift has at most linear growth. Since the diffusion  coefficient is constant, standard existence and uniqueness results for stochastic differential equations yield a unique global strong solution.
    %\end{proof}

    %Evoking the previous lemma we can conclude that the regularized particle system is well-posed and admits a unique global strong solution. 

\subsection{Evolution of the main moments}
    We introduce a test function
    \(\varphi\in C_c^\infty(\mathbb R^d)\) and apply the multidimensional
    It\^o formula, which gives
    \begin{equation}\label{eq:ITO}
    \begin{split}
    d\varphi(V_i(t))
 &=\nabla\varphi(V_i(t))\cdot
    \left[ -V_i(t)\left(1+\left[f_{\epsilon}^N(V_i(t),t)\right]^\alpha
        \right)
    \right]dt
    \\
    &\quad
    +
    \sigma\sqrt{2}\,
    \nabla\varphi(V_i(t))\cdot dW_i(t)
    +
    \sigma^2
    \nabla^2\varphi(V_i(t)):I\,dt,
    \end{split}\end{equation}
    where \(\nabla^2\varphi\) denotes the Hessian matrix and
    \[
        A:B=\operatorname{Tr}(A^\top B).
    \]
Define the expected first moment by
\[
m_N(t)=
\int_{\mathbb R^d} v\,d\bar f^N(v,t)
=
\mathbb E\!\left[\frac1N\sum_{i=1}^N V_i(t)\right]
\in\mathbb R^d,
\qquad
\bar f^N(v,t):=\mathbb E[f^N(v,t)].
\]
Averaging~\eqref{eq:SDE} over the particles and taking
expectations, assuming integrability of the drift, yields
\[
\frac{d}{dt}m_N(t)
=
-m_N(t)
-\frac1N\sum_{i=1}^N
\mathbb E\!\left[
V_i(t)\left[f_\varepsilon^N(V_i(t),t)\right]^\alpha
\right],
\]
or equivalently
\[
\frac{d}{dt}m_N(t)
=
-m_N(t)
-\mathbb E\!\left[
\int_{\mathbb R^d}
v\left[f_\varepsilon^N(v,t)\right]^\alpha
\,df^N(v,t)
\right].
\]
Therefore, the first moment is not generally conserved, and its evolution is not closed in terms of $m_N(t)$ alone. We define the empirical mean and second order moment by
\[
\overline V(t):=\frac1N\sum_{i=1}^N V_i(t)\in\mathbb R^d,
\qquad
M_2^N(t):=\frac1N\sum_{i=1}^N |V_i(t)|^2.
\]
Therefore, the empirical variance is given by
\[
\mathcal V_N(t)=\frac1N\sum_{i=1}^N |V_i(t)-\overline V(t)|^2
=M_2^N(t)-|\overline V(t)|^2.
\]
From which, we get $\mathcal V_N(t)\leq M_2^N(t)$. Since  $f_\varepsilon^N\geq0$, $\alpha>0$, and assuming that
$\mathbb E[M_2^N(0)]<\infty$, since $\Delta_v |v|^2=2d$, It\^o's formula applied
to~\eqref{eq:SDE} with $\varphi(v) = |v|^2$ gives
\[
\begin{aligned}
dM_2^N(t)
={}&
\left(
-2M_2^N(t)
-\frac2N\sum_{i=1}^N |V_i(t)|^2
\left[f_\varepsilon^N(V_i(t),t)\right]^\alpha
+2d\sigma^2
\right)dt\\
&+
\frac{2\sqrt{2\sigma^2}}{N}
\sum_{i=1}^N V_i(t)\cdot dW_i(t).
\end{aligned}
\]
Taking expectations and exploiting the nonnegativity of the nonlinear term yields
\[
\frac{d}{dt}\mathbb E[M_2^N(t)]
\leq -2\mathbb E[M_2^N(t)]+2d\sigma^2.
\]
Consequently, we get
\[
\mathbb E[M_2^N(t)]
\leq
e^{-2t}\mathbb E[M_2^N(0)]
+d\sigma^2(1-e^{-2t}),
\]
and hence
\begin{equation}
\label{eq:bound_energy}
\mathbb E[\mathcal V_N(t)]
\leq
e^{-2t}\mathbb E[M_2^N(0)]
+d\sigma^2(1-e^{-2t})
\leq
\max\left\{\mathbb E[M_2^N(0)],d\sigma^2\right\}.
\end{equation}
In particular, we get
\[
\limsup_{t\to+\infty}\mathbb E[\mathcal V_N(t)]
\leq d\sigma^2.
\]
If $\overline V(0)=0$ almost surely, then
$M_2^N(0)=\mathcal V_N(0)$, so that
\[
\mathbb E[\mathcal V_N(t)]
\leq
e^{-2t}\mathbb E[\mathcal V_N(0)]
+d\sigma^2(1-e^{-2t}).
\]

\begin{remark}
We have observed that the first moment is not generally conserved, and its evolution is not closed in terms of $m_N(t)$ alone. In particular, the condition $m_N(0)=0$ does not by itself imply that $m_N(t)=0$ for subsequent times. However, supposing that
\[
f_\varepsilon^N(v,t)
=
\frac1N\sum_{j=1}^N \psi_\varepsilon(v-V_j(t)),
\qquad
K_\varepsilon(-v)=\psi_\varepsilon(v),
\]
and that the initial joint law satisfies
\[
(V_1(0),\ldots,V_N(0))
\overset{\mathrm{law}}=
(-V_1(0),\ldots,-V_N(0)),
\]
 this symmetry is preserved by the particle dynamics. Indeed, simultaneous reflection of the particle positions leaves $f_\varepsilon^N(V_i(t),t)$ unchanged and reverses the sign of the drift, while the reflected Brownian motions have the same joint law as the original ones. Consequently we have that
\[
\mathbb E\!\left[
\int_{\mathbb R^d}
v\left[f_\varepsilon^N(v,t)\right]^\alpha
\,df^N(v,t)
\right]=0.
\]
Thus 
\[
\dfrac{d}{dt}
m_N(t)=-m_N(t)
\]
and, since the initial symmetry
implies $m_N(0)=0$, we have
\[
m_N(t)=0,\qquad t\geq0.
\]
\end{remark}

\subsection{Moment evolution for the linearized system}
Let $\alpha>0$, $\sigma>0$, and consider the equilibrium density
\[
f_\infty(v)
=
\left[
\exp\left(\lambda+\frac{\alpha|v|^2}{2\sigma^2}\right)-1
\right]^{-1/\alpha},
\qquad \lambda>0,
\]
corresponding to the formal steady state of \eqref{eq:FP}. Indeed, a direct calculation shows that this quantity is solution to
\[
\sigma^2\nabla_v f_\infty(v)
+
v f_\infty(v)\bigl(1+(f_\infty(v))^\alpha\bigr)=0.
\]
Replacing $f_\varepsilon^N$ in~\eqref{eq:SDE} by $f^\infty(v)$
gives the system
\[
dV_i(t)
=
-V_i(t)\bigl(1+(f_\infty(V_i(t)))^\alpha\bigr)\,dt
+\sqrt{2\sigma^2}\,dW_i(t),
\qquad i=1,\ldots,N.
\]
The drift is now deterministic and globally Lipschitz, since
$\lambda>0$, and the particles no longer interact. Recalling the definition of the empirical density $f^N(v,t)$ \eqref{eq:empirical_density} and the expected density $\bar f^N(v,t) = \mathbb E[f^N]$, we get that  $\bar f^N$ satisfies the linear Fokker--Planck equation
\[
\partial_t\bar f^N
=
\nabla_v\cdot\left[
v\bigl(1+(f_\infty)^\alpha\bigr)\bar f^N
\right]
+\sigma^2\Delta_v\bar f^N.
\]
Its first moment
\[
m_N(t):=\int_{\mathbb R^d}v\,d\bar f^N(v,t)
\]
is such that
\[
\frac{d}{dt}m_N(t)
=
-m_N(t)
-\int_{\mathbb R^d}v(f_\infty(v))^\alpha
\,d\bar f^N(v,t).
\]
Although this equation is not closed in terms of $m_N$ alone,
since $f_\infty(-v) = f_\infty(v)$,  we get preservation of the symmetry. Thus, if
\[
\bar f^N(v,0)=\bar f^N(-v,0)
\qquad
\text{for every}\;v\in\mathbb R^d,
\]
then $m_N(t)=0$ for every $t\geq0$. Furthermore, assuming a finite initial expected second moment
\[
S_N(0)=\mathbb E[M_2^N(0)] = \int_{\mathbb R^d}|v|^2\,d\bar f^N(v,0)<+\infty,
\]
the It\^o's formula yields
\[
\frac{d}{dt}S_N(t)
=
-2S_N(t)
-2\int_{\mathbb R^d}|v|^2(f_\infty(v))^\alpha
\,d\bar f^N(v,t)
+2d\sigma^2.
\]
Consequently,
\[
S_N(t)
\leq e^{-2t}S_N(0)+d\sigma^2(1-e^{-2t}).
\]
In particular, if $C_0:=\sup_N S_N(0)<\infty$, then
\[
\sup_{N\geq1,\;t\geq0}S_N(t)
\leq C:=\max\{C_0,d\sigma^2\}.
\]
    \subsection{Formal derivation of the meanfield equation}

    In this section, we show that in the limit $N \to +\infty$ the particle system \eqref{eq:SDE} converges to the solution of the Fokker-Planck equation \eqref{eq:FP}. Similar computations are typically performed for large interacting systems and more general models, see \cite{CIP,CDTZ,CFRT,CFTV,FPZ,G,PTTM,T}. Summing over the contribution of all particles, we
    obtain
    \begin{align*}
    \frac{1}{N}\sum_{i=1}^N d\varphi(V_i(t))
    &=
    \frac{1}{N}\sum_{i=1}^N
    \nabla\varphi(V_i(t))\cdot
    \left[
        -V_i(t)
        \left(
            1+
            \left[f_{\varepsilon}^N(V_i(t),t)\right]^\alpha
        \right)
    \right]dt
    \\
    &\quad
    +
    \frac{\sigma\sqrt{2}}{N}
    \sum_{i=1}^N
    \nabla\varphi(V_i(t))\cdot dW_i(t)
    \\
    &\quad
    +
    \frac{\sigma^2}{N}
    \sum_{i=1}^N
    \nabla^2\varphi(V_i(t)):I\,dt,
    \end{align*}
    which yields
    \begin{align*}
    \dfrac{\partial}{\partial t}\langle f^N,\varphi\rangle
    &=
    \left\langle
        f^N,
        \nabla\varphi\cdot
        \left[
            -v
            \left(
                1+
                \left[f_{\varepsilon}^N(v,t)\right]^\alpha
            \right)
        \right]
    \right\rangle
    +
    \left\langle
        f^N,
        \sigma^2\nabla^2\varphi:I
    \right\rangle.
    \end{align*}
    After integrating by parts, we obtain
    \begin{align*}
    \dfrac{\partial}{\partial t}\langle f^N,\varphi\rangle
    &-
    \left\langle
        \nabla\cdot
        \left[
            v
            \left(
                1+
                (f_{\varepsilon}^N)^\alpha(v,t)
            \right)
            f^N
        \right],
        \varphi
    \right\rangle
    -
    \left\langle
        \sigma^2\Delta f^N,
        \varphi
    \right\rangle
    =0.
    \end{align*}
    The corresponding equation in strong form reads
    \begin{equation}\label{weak.micro}
        \dfrac{\partial}{\partial t} f^N
        =
        \nabla\cdot
        \left[
            v
            \left(
                1+
                (f_{\epsilon}^N)^\alpha(v,t)
            \right)
            f^N
        \right]
        +
        \sigma^2\Delta f^N.
    \end{equation}
The uniform second-moment estimate in \eqref{eq:bound_energy} implies that the family
of expected empirical measures
$\{\mathbb E[f^N]:N\geq1,\ t\geq0\}$
is uniformly tight. Therefore, we obtained that the family of expected empirical measures is uniformly
tight. By Prokhorov's theorem, for every fixed $t\geq0$,
there exist a subsequence $N_k\to\infty$ and a probability
measure $ f\in\mathcal P(\mathbb R^d)$ such that
\[
 f^{N_k}\rightharpoonup f
\qquad\text{as }k\to\infty.
\]
Thus, formally passing to the limits
    \[
        k\to\infty
        \qquad\text{and}\qquad
        \varepsilon\to0,
    \]
we recover \eqref{eq:FP}.

    \section{Large-Time Behavior}\label{sect:entropy}

\subsection{Entropy Functionals}
The nonlinear Fokker-Planck equation can be formulated as a gradient flow associated with a suitable entropy functional and a nonlinear mobility. This formulation provides a natural framework for characterizing the equilibrium states and the corresponding entropy dissipation. To this end, we introduce the nonlinear mobility
    \begin{equation*}
        m(r)=r(1+r^\alpha),
    \end{equation*}
    and the confinement potential
    \begin{equation*}
        P(v)=\frac{|v|^2}{2}, \qquad v\in \mathbb R^d.
    \end{equation*}
We define $U(r)$, with $U(0)=0$, by
\[
    U(r)
    :=
    \frac{\sigma^2}{\alpha}
    \int_0^r
    \log\left(\frac{s^\alpha}{1+s^\alpha}\right)\,ds,
    \qquad r\geq0.
\]
For $r>0$, from the above definition we obtain
\begin{equation}\label{eq:U}
\begin{aligned}
    U'(r)
    &=
    \frac{\sigma^2}{\alpha}
    \log\left(\frac{r^\alpha}{1+r^\alpha}\right),\\
    U''(r)
    &=
    \frac{\sigma^2}{r(1+r^\alpha)}
    =
    \frac{\sigma^2}{m(r)}.
\end{aligned}
\end{equation}
The corresponding entropy functional is given by
\begin{equation}\label{eq:energy}
    H[f]
    =
    \int_{\mathbb R^d}
    \left(U(f(v))+P(v)f(v)\right)\,dv,
\end{equation}
whenever the integral is well defined and finite. The following proposition establishes the connection between this functional and the nonlinear Fokker-Planck dynamics.

\begin{proposition}[Formal gradient-flow formulation]
\label{prop:formal-GF}
For smooth positive densities, the nonlinear Fokker--Planck
equation~\eqref{eq:FP} can be written as
\begin{equation}\label{eq:GF}
    \partial_t f
    =
    \nabla_v\cdot
    \left[
        m(f)\nabla_v\left(U'(f)+P\right)
    \right].
\end{equation}
Thus, it admits a formal generalized gradient-flow representation associated with the entropy $H$ and the mobility $m$.
\end{proposition}

\begin{proof}
By~\eqref{eq:U},
\[
    m(f)\nabla_v U'(f)
    =
    m(f)U''(f)\nabla_v f
    =
    \sigma^2\nabla_v f.
\]
Moreover, $\nabla_v P(v)=v$, so
\[
    m(f)\nabla_v P
    =
    vf(1+f^\alpha).
\]
Consequently,
\[
    m(f)\nabla_v\left(U'(f)+P\right)
    =
    \sigma^2\nabla_v f+vf(1+f^\alpha).
\]
Taking the divergence yields~\eqref{eq:FP}.
\end{proof}
A direct consequence of the gradient-flow structure is the monotonicity of the entropy along sufficiently regular solutions.

\begin{proposition}[Formal entropy dissipation]
\label{prop:dissipation}
Let $f$ be a smooth positive solution of~\eqref{eq:FP}.
Assume that the entropy and the expressions below are finite,
that differentiation under the integral is justified,
and that the boundary terms at infinity vanish.
Then
\begin{equation}\label{eq:dissipation}
    \frac{d}{dt}H[f(t)]
    =
    -
    \int_{\mathbb R^d}
    m(f)
    \left|
        \nabla_v\left(U'(f)+P\right)
    \right|^2\,dv
    \leq0.
\end{equation}
In particular, $H[f(t)]$ is non-increasing.
\end{proposition}

\begin{proof}
Set $\xi:=U'(f)+P$. Differentiating the entropy and
applying~\eqref{eq:GF}, we obtain
\[
\begin{aligned}
    \frac{d}{dt}H[f(t)]
    &=
    \int_{\mathbb R^d}\xi\,\partial_t f\,dv\\
    &=
    \int_{\mathbb R^d}
    \xi\,\nabla_v\cdot\left(m(f)\nabla_v\xi\right)\,dv\\
    &=
    -\int_{\mathbb R^d}m(f)|\nabla_v\xi|^2\,dv.
\end{aligned}
\]
The last equality follows by integration by parts.
Since $m(f)\geq0$, the conclusion follows.
\end{proof}

The functional $H$ in~\eqref{eq:energy} is the entropy associated
with generalized Kaniadakis--Quarati equations; see, for
example,~\cite{CHR,CHW,CDTZ}. The dissipation
identity~\eqref{eq:dissipation} provides a Lyapunov structure
for the analysis of long-time behavior and a foundation for
the construction of entropy-dissipating numerical schemes.

\begin{remark}[Regularity and stationary states]
The gradient-flow formulation and entropy-dissipation identity
above do not require any regularity assumption on a stationary
state. Their derivation concerns the evolving density $f$ and
relies on its positivity, regularity, and integrability.

To characterize a positive stationary density with vanishing
entropy dissipation, assume that $f_\infty\in C^1(\mathbb R^d)$.
Since $m(f_\infty)>0$, vanishing dissipation implies
\[
    \nabla_v\left(U'(f_\infty)+P\right)=0.
\]
Consequently, there exists a constant $C$ such that
\[
    U'(f_\infty(v))+\frac{|v|^2}{2}=C,
\]
and hence
\[
    f_\infty(v)
    =
    \left[
        \exp\left(
            \lambda+\frac{\alpha|v|^2}{2\sigma^2}
        \right)-1
    \right]^{-1/\alpha},
    \qquad
    \lambda=-\frac{\alpha C}{\sigma^2}.
\]
For $\lambda>0$, this profile is smooth, positive, and
integrable on $\mathbb R^d$, and satisfies the zero-flux identity
\[
    \sigma^2\nabla_v f_\infty
    +vf_\infty\bigl(1+(f_\infty)^\alpha\bigr)=0.
\]
At $\lambda=0$, the profile is singular at the origin,
so the preceding classical calculation applies only on
$\mathbb R^d\setminus\{0\}$. Its mass is finite precisely
when $\alpha d>2$. 
\end{remark}

\subsection{Exponential Relaxation for the Linearized Model}
    
    Establishing convergence to equilibrium in the presence of the nonlinear drift presents significant analytical challenges. To investigate the exponential convergence towards the Bose-Einstein equilibrium, we consider a linearized version of the nonlinear Fokker-Planck equation, obtained by replacing the distribution appearing in the nonlinear drift with the stationary profile \(f_\infty\). The resulting equation reads
    \begin{equation} \label{eq:lineal-fp}       
    \partial_t f(v,t)
    =
    \frac{\partial}{\partial v}\left[
    v\left(1+f_\infty^\alpha(v)\right)f(v,t)
    + \sigma^2 \frac{\partial}{\partial v} f(v,t)
    \right].
    \end{equation}
    This formulation is closely related to the numerical method introduced in the following section, where a surrogate distribution is employed in the nonlinear drift to preserve the Bose-Einstein equilibrium as the asymptotic stationary state. In this simplified setting, we establish exponential convergence to equilibrium by means of weighted energy estimates and a suitable weighted Poincaré inequality. The connection between the trend to equilibrium of general n-dimensional Fokker-Planck equations and its connection to weighted Poincaré inequalities has been presented in  \cite{FPTT2}. 
    
    Let us recall the Fokker-Planck equation with generalized drift and diffusion coefficients
    \begin{equation*}
        \frac{\partial}{\partial t}f(x,t) = \frac{\partial}{\partial x}(Q(x)f(x,t))+ \frac{\partial^2}{\partial x^2}(P(x)f(x,t)),
    \end{equation*}
    coupled with no flux boundary conditions which ensure mass preservation and the stationary state given by
    \begin{equation*}
        f_{\infty}(x)=\frac{C}{P(x)}\exp\Big\{ -\int_{-\infty}^x \frac{Q(y)}{P(y)}dy\Big\}.
    \end{equation*}
    where $C$ is a normalization constant. Let $X$ be a random variable distributed according to $f_{\infty}(x)$ and assume $Q(x)$ is a $C^1$ function satisfying $Q'(x)>0$. Then for any smooth function $\phi$ such that $\phi(X)$ has finite variance the weighted Poincaré inequality reads as follows
    \begin{equation}\label{eq:poincare}        
        Var[\phi(X)] \leq E [w(X)[\phi'(X)]^2].
    \end{equation}
    where the suitable weight in the equality is given by
    \begin{equation*}
        w(x)=\frac{P(x)}{Q'(x)}.
    \end{equation*}
    For our linearized model, where $Q(v)=v(1+f_\infty^\alpha(v))$ and $P(v)=\sigma^2$, the suitable weight in the Poincaré inequality reads
    \begin{equation*}
        w(v)=\frac{\sigma^2}{\partial_v \left[(1+f_\infty^\alpha(v))v\right]},
    \end{equation*}
    where we set to determine for which values of $v$ we have $Q'(v)>0$ and thus the Poincaré inequality is valid. To do so, we make use of the explicit form of $f_\infty(v)$ given by \eqref{eq:bose-einstein}. By direct computation, we have
    \begin{equation*}
        \frac{\partial}{\partial v} \left[(1+f_\infty^\alpha(v))v\right] = \frac{e^{\alpha (\frac{v^2}{2} + \lambda)}\{(e^{\alpha (\frac{v^2}{2} + \lambda)}-1)-\alpha v^2\}}{ (e^{\alpha (\frac{v^2}{2} + \lambda)}-1)^{2}}.
    \end{equation*}
    By direct analysis it can be observed that such quantity is positive given that 
    \begin{equation*}
        \alpha \lambda \geq \ln 2 -\frac{1}{2}.
    \end{equation*}
    In the critical case $\lambda = 0$ this condition is not satisfied meaning that the confining potential is not strictly convex. In this case, we cannot resort on classical results on exponential convergence in relative entropy \cite{OV}.
    Furthermore, the fact that we are dealing with probability distributions implies that $f_\infty(v)$ must have unitary mass. Therefore, for each value of $\alpha$, the parameter $\lambda(\alpha)$ must be chosen such that the normalization condition is satisfied. 
    %In Figure \ref{fig:graph_mass}, we observe the product of $\lambda(\alpha) \cdot\alpha$ where for each value of $\alpha$ we find the corresponding value of $\lambda$ that ensures unitary mass. 
    %Indeed this shows that the condition $\alpha \lambda \geq \ln 2 - 1/2$ is satisfied for the range of $\alpha$ in the subcritical regime and thus we can make use of the Poincaré inequality in this regime. For bigger masses the inequality still holds given that it is a constant which ultimately cancels out.
    %\begin{figure}
    %    \centering
    %    \includegraphics[width=0.82\textwidth]{Images/graph_mass.eps}
    %    \caption{Value of $\lambda(\alpha)$ which ensures unitary mass for a given value of $\alpha$. The red dashed line corresponds to the threshold $\ln 2 - 1/2$. This illustrates the condition under which the Poincaré inequality is valid which as we can observe is valid for the range of $\alpha$ in the subcritical regime.}
    %   \label{fig:graph_mass}
    %\end{figure}
    Making use of this inequality we can pose the following result for the linearized Fokker-Planck equation. 
    
    \begin{theorem}[Exponential convergence to equilibrium]
    \label{thm:linearized_convergence}
    Let $f_0$ and $g_0$ be two different initial data for the Cauchy problem for equation \eqref{eq:lineal-fp} coupled with no flux boundary conditions with same initial mass $M$. Let $f_\infty(v)$ be the stationary solution to the generalized Kaniadakis-Quarati \eqref{eq:FP} satisfying the Poincaré inequality \eqref{eq:poincare} with finite first order moment
    \begin{equation*}
\int_{\mathbb{R}}vf_{\infty}(v)dv < \hat{C}.
    \end{equation*}
    Defining $u(v,t)=f(v,t)-g(v,t)$ as the difference between the two solutions we can find the following bound
    \begin{equation*}
        H(t)\leq H(0)\exp\{-2t/C_p\},
    \end{equation*}
    where $H(t)$ is the weighted energy functional
    \begin{equation*}
        H(t)
        =
        \int_{\mathbb R}
        \frac{u^2(v,t)}{f_\infty(v)}\,dv.
    \end{equation*}
    Then the time evolution of the Cram\'er distance for the cumulative distribution functions decays exponentially in time as
    \begin{equation*}
    \int_{\mathbb{R}}|F(v,t)-G(v,t)|^2dv\leq \hat{C} H(t) \leq \hat{C} H(0) \exp\{-2t/C_p\}
    \end{equation*}    
    \end{theorem}
    
    \begin{proof}
    Using the equation satisfied by the stationary distribution    
    \begin{equation*}
v(1+f(v)_\infty^\alpha)+\frac{\partial_v f_\infty(v)}{f_\infty(v)}=0,
    \end{equation*}
    we can write the time evolution for $u(v,t)$ as
    \begin{equation*}
        \partial_t u
        =
        \partial_v\left[
            \partial_v u
            -\frac{\partial_v f_\infty}{f_\infty}u
        \right]
        =
        \partial_v\left[
            f_\infty
            \partial_v\left(\frac{u}{f_\infty}\right)
        \right].
    \end{equation*}        
    We set to study the time evolution of the weighted energy functional $H(t)$
    \begin{equation*}
    \begin{aligned}
        \frac{d}{dt}H(t)
        &=
        2\int_{\mathbb R}
        \frac{u(v,t)}{f_\infty(v)}
        \partial_t u(v,t)\,dv
        \\
        &=
        2\int_{\mathbb R}
        \frac{u}{f_\infty}
        \partial_v\left[
            f_\infty
            \partial_v\left(\frac{u}{f_\infty}\right)
        \right]dv.
    \end{aligned}
    \end{equation*}
    Integrating by parts, and assuming that the boundary
    terms vanish, we obtain
    \begin{equation*}
        \frac{d}{dt}H(t)
        =
        -2\int_{\mathbb R}
        f_\infty
        \left|
            \partial_v\left(\frac{u}{f_\infty}\right)
        \right|^2dv.
    \end{equation*}    
    Defining the dissipation functional
    \begin{equation*}
        \mathcal D(t)
        =
        \int_{\mathbb R}
        f_\infty
        \left|
            \partial_v\left(\frac{u}{f_\infty}\right)
        \right|^2dv,
    \end{equation*}
    we obtain the identity
    \begin{equation*}
        \frac{d}{dt}H(t)=-2\mathcal D(t).
    \end{equation*}    
    Next, let
    \begin{equation*}
        \varphi(v,t)
        =
        \frac{u(v,t)}{f_\infty(v)}.
    \end{equation*}
    Since $f$ and $g$ have the same mass,
    \begin{equation*}
        \int_{\mathbb R}u(v,t)\,dv=0,
    \end{equation*}
    and consequently its weighted mean with respect to the stationary distribution is zero
    \begin{equation*}
        \int_{\mathbb R}
        \varphi(v,t)f_\infty(v)\,dv=0.
    \end{equation*}
    Applying the Poincaré inequality to such function we obtain the following bound    
    \begin{equation*}
        \int_{\mathbb R}
        \frac{u^2}{f_\infty}\,dv
        \leq
        C_P
        \int_{\mathbb R}
        f_\infty
        \left|
            \partial_v\left(\frac{u}{f_\infty}\right)
        \right|^2dv.
    \end{equation*}
    Thus, we have
    \begin{equation*}
        H(t)\leq C_P\mathcal D(t).
    \end{equation*}    
    Combining this estimate with the energy identity yields
    \begin{equation*}
        \frac{d}{dt}H(t)
        =
        -2\mathcal D(t)
        \leq
        -\frac{2}{C_P}H(t).
    \end{equation*}
    By Grönwall's inequality we obtain that the weighted energy functional has an exponential decay
    \begin{equation*}        
        H(t)
        \leq
        H(0)e^{-2t/C_P}.
    \end{equation*}
    Furthermore, we observe that using the equality of the total masses of the two different solutions we have for $v>0$    
    \begin{equation*}
        F(v,t)-G(v,t)
        =
        -\int_v^\infty u(y,t)\,dy.
    \end{equation*}
    By the Cauchy-Schwarz inequality,
    \begin{equation*}
    \begin{aligned}
        |F(x,t)-G(x,t)|^2
        &=
        \left|
            \int_v^\infty
            \frac{u(y,t)}{\sqrt{f_\infty(y)}}
            \sqrt{f_\infty(y)}\,dy
        \right|^2
        \\
        &\leq
        \left(
            \int_v^\infty
            \frac{u^2(y,t)}{f_\infty(y)}\,dy
        \right)
        \left(
            \int_x^\infty f_\infty(y)\,dy
        \right)
        \\
        &\leq
        H(t)\int_x^\infty f_\infty(y)\,dy.
    \end{aligned}
    \end{equation*}
    Integrating over the positive half-line gives
    \begin{equation*}
    \begin{aligned}
        \int_0^\infty
        |F(v,t)-G(v,t)|^2\,dv
        &\leq
        H(t)
        \int_0^\infty
        \int_v^\infty f_\infty(y)\,dy\,dv
        \\
        &=
        H(t)
        \int_0^\infty y f_\infty(y)\,dy,
    \end{aligned}
    \end{equation*}
    where we have exchanged the order of integration. Similarly, for $v<0$,
    \begin{equation*}
        F(v,t)-G(v,t)
        =
        \int_{-\infty}^{x}u(y,t)\,dy.
    \end{equation*}
    Applying the Cauchy-Schwarz inequality,
    \begin{equation*}
    \begin{aligned}
        |F(v,t)-G(v,t)|^2
        &\leq
        \left(
            \int_{-\infty}^{v}
            \frac{u^2(y,t)}{f_\infty(y)}\,dy
        \right)
        \left(
            \int_{-\infty}^{v}
            f_\infty(y)\,dy
        \right)
        \\
        &\leq
        H(t)
        \int_{-\infty}^{v}f_\infty(y)\,dy.
    \end{aligned}
    \end{equation*}    
    Integrating over the negative half-line yields
    \begin{equation*}
    \begin{aligned}
        \int_{-\infty}^{0}
        |F(v,t)-G(v,t)|^2\,dv
        &\leq
        H(t)
        \int_{-\infty}^{0}
        \int_{-\infty}^{v}
        f_\infty(y)\,dy\,dv
        \\
        &=
        H(t)
        \int_{-\infty}^{0}
        |v|f_\infty(v)\,dv.
    \end{aligned}
    \end{equation*}
    Combining the two estimates, we conclude that
    \begin{equation*}
    \begin{aligned}
        \int_{\mathbb R}
        |F(v,t)-G(v,t)|^2\,dv    
        \leq
        H(t)
        \int_{\mathbb R}
        |v|f_\infty(v)\,dv.
    \end{aligned}
    \end{equation*}
    Using the information of the finite first order moment, we obtain
    \begin{equation*}                
        \int_{\mathbb R}
        |F(v,t)-G(v,t)|^2\,dv \leq \hat{C}H(0)e^{-2t/C_P},     
    \end{equation*}
    which concludes the proof.
    \end{proof}

    \begin{remark}
        In \cite{Guidolin,Guido2} the authors focus their study on the following nonlinear conservation equation with viscosity
        \begin{equation}
        \label{eq:nonlinear_viscosity}
        \frac{\partial}{\partial t} f(x,t) = \frac{\partial^2}{\partial x^2} f(x,t) + \beta(t) \frac{\partial}{\partial x} \bigl(x f(x,t)^{p+1}\bigr)        . 
        \end{equation}
        with $0 \leq p \leq 2$. The interesting fact arises from the fact that the nonlinear Fokker-Planck equation \eqref{eq:FP} and \eqref{eq:nonlinear_viscosity} are related under a suitable transformation of variables. In particular we consider
        \begin{equation}
            \label{eq:ansatz}
            f(x,t) = \frac{1}{\alpha(t)}
            V\bigl(y,\tau(t)\bigr),
            \qquad y:= \frac{x}{\alpha(t)}.
        \end{equation}
        and if we take the following choices for the functions \(\tau(t)\), \(\beta(t)\), and \(\alpha(t)\) to be
        \begin{equation*}
            \tau(t) = \log \alpha(t), \quad \beta(t) = \frac{1}{\alpha^{2-p}(t)}, \quad \alpha(t) = \sqrt{2t+1}.
        \end{equation*}
        Then the transformed equation for \(V(y,\tau)\) recovers 
        \begin{equation*}        
            \frac{\partial}{\partial \tau} V
            = \frac{\partial^2}{\partial y^2} V
            + \frac{\partial}{\partial y} \Bigl[y\,V(1 + V^p)\Bigr],
        \end{equation*}
        that is of the form \eqref{eq:FP} in dimension $d=1$. The advantage of this relationship is that analysis done on the transformed problem can provide insights into the behavior of the original equation for the full model. 
    \end{remark}

    \section{Structure-Preserving Numerical Scheme}
    \label{sect:Numerical-Scheme}

    In this section, we introduce the numerical scheme employed for the approximation of \eqref{eq:FP} and discuss its main structural properties, including the preservation of non-negative solutions, the asymptotic steady state, and the dissipation of the discrete entropy. The proposed discretization is based on the structure-preserving approach developed in \cite{PZ} for nonlocal Fokker-Planck equations. The advantage of the proposed numerical approach relies on the preservation of relevant structural properties of the continuous problem like positivity, large time behavior and entropy dissipation. We also mention \cite{BCF,CHJS,Z} for related approaches and extensions.

    \subsection{Chang--Cooper-type Schemes}

    We first introduce a surrogate distribution $g = g(v,t)$, $v \in \mathbb R^d$, $t\ge0$, and we consider the modified Fokker-Planck equation in conservative form
    \begin{equation}
    \label{eq:formal-flux}
        \frac{\partial}{\partial t} f(v,t)
        =
        \nabla_v\cdot\mathcal{F}[f,g](v,t),
    \end{equation}
    where
    \begin{equation}
    \label{eq:continuous-flux}
        \mathcal{F}[f,g](v,t)
        =
        v\left(1+g^\alpha(v,t)\right)f(v,t)
        +
        \sigma^2\nabla_v f(v,t).
    \end{equation}
    The distribution $g$ is such that 
    \begin{equation}
    \label{eq:g-condition}
        \lim_{t\to +\infty}g(v,t) = f_\infty(v),
    \end{equation}
    being $f_\infty$ the asymptotic state of \eqref{eq:FP}. We will specify the form of $g(v,t)$ at the end of this section. 

    Following the approach in \cite{PZ},  we derive the scheme in the case $d=1$ which con be extended to arbitrary dimensions. Let $\{v_j\}_{j=0}^{N_v}$ be a uniform discretization of the computational domain $\Omega \subset \mathbb R^d$, with
    \[
        \Delta v=v_{j+1}-v_j,
    \]
    and let $f_j(t)$ denote an approximation of $f(v_j,t)$. A conservative semi-discretization of Equation~\eqref{eq:formal-flux} is given by
    \begin{equation}
    \label{eq:semi-discrete}
        \frac{df_j(t)}{dt}
        =
        \frac{
            \mathcal{F}_{j+\frac12}
            -
            \mathcal{F}_{j-\frac12}
        }{\Delta v},
    \end{equation}
    where $\mathcal{F}_{j\pm\frac12}$ denotes the numerical flux at the cell interfaces
    $v_{j+\frac12}=v_j + \Delta v/2$. Following the Chang-Cooper construction, we define
    \begin{equation}
    \label{eq:num_flux}
        \mathcal{F}_{j+\frac12}
        =
        \mathcal{C}_{j+\frac12}
        \widetilde f_{j+\frac12}
        +
        \sigma^2
        \frac{f_{j+1}-f_j}{\Delta v},
    \end{equation}
    where
    \begin{equation}
    \label{eq:f-tilde}
        \widetilde f_{j+\frac12}
        =
        (1-\delta_{j+\frac12})f_{j+1}
        +
        \delta_{j+\frac12}f_j
    \end{equation}
    is a convex combination of the solution at two consecutive grid points. The drift  $\mathcal{C}_{j+\frac12}$ and nonlocal weights $\delta_{j+\frac12}$ are determined by imposing the discrete flux to reproduce the quasi steady-state approximation of the continuous problem. Indeed, imposing $\mathcal{F}_{j+\frac12}=0$ from \eqref{eq:num_flux} we get
    \begin{equation}
    \label{cond.1}
        \frac{f_{j+1}}{f_j}
        =
        \frac{
            \dfrac{\sigma^2}{\Delta v}
            -
            \delta_{j+\frac12}\mathcal{C}_{j+\frac12}
        }{
            \dfrac{\sigma^2}{\Delta v}
            +
            (1-\delta_{j+\frac12})\mathcal{C}_{j+\frac12}
        }.
    \end{equation}
    By imposing the corresponding condition at  the continuous level, i.e. $\mathcal{F}[f,g]=0$, we get
    \begin{equation*}
        \dfrac{\partial}{\partial v} \log(f(v,t))
        =
        -
        \frac{v(1+g^\alpha(v,t))}{\sigma^2}.
    \end{equation*}
    which corresponds in the interval $[v_j,v_{j+1}]$
    \begin{equation}
    \label{cond.2}
        \frac{f(v_{j+1},t)}{f(v_j,t)}
        =
        \exp\left[-\lambda_{j+\frac12}\right],
    \end{equation}
    where
    \begin{equation}
    \label{lambdas}
        \lambda_{j+\frac12}
        =
        \frac{1}{\sigma^2}
        \int_{v_j}^{v_{j+1}}
        v\left(1+g^\alpha(v,t)\right)\,dv.
    \end{equation}
    Accordingly, we define
    \begin{equation}
    \label{eq:C-weight}
        \mathcal{C}_{j+\frac12}
        =
        \frac{\sigma^2}{\Delta v}\lambda_{j+\frac12}
        =
        \frac{1}{\Delta v}
        \int_{v_j}^{v_{j+1}}
        v\left(1+g^\alpha(v,t)\right)\,dv.
    \end{equation}
    Equating the discrete and continuous steady-state ratios leads to the following weight definition
    \begin{equation}
    \label{eq:delta}
        \delta_{j+\frac12}
        =
        \frac{1}{\lambda_{j+\frac12}}
        -
        \frac{1}{\exp(\lambda_{j+\frac12})-1},
    \end{equation}
    where $\lambda_{j+\frac{1}{2}}$ has been defined in \eqref{lambdas}.
    The accuracy with which the steady state is captured therefore depends on the approximation of the integral in Equation~\eqref{lambdas}. In particular, higher-order quadrature formulas can be employed for the computation of $\lambda_{j+\frac12}$ without modifying the structure of the numerical flux, see \cite{PZ}. 

\begin{remark}
Setting $g=f$ in \eqref{eq:continuous-flux} recovers the original nonlinear Fokker-Planck equation \eqref{eq:FP}. This choice, however, requires reconstructing $f$ from its nodal values to evaluate the nonlinear drift in \eqref{lambdas}. Anyway, if $f$ blows up at a finite time $T^\ast$, a bounded reconstruction can no longer represent the singular profile at $T^\ast$. If the solution loses regularity, the term $f^\alpha$ in \eqref{lambdas} has no pointwise interpretation. This limitation motivates the introduction of the separate surrogate $g$ for the evaluation of the drift. 
\end{remark}

    \begin{remark}
In more then one dimension we may introduce a dimensional splitting as presented in \cite{PZ}. 
    \end{remark}

    \subsection{Choice of the Surrogate Model}

    Recalling Equation~\eqref{lambdas}, the computation of the numerical weights requires the evaluation of the nonlinear contribution appearing in the drift. In our formulation, the original distribution $f(v,t)$ in this term is replaced by a surrogate distribution $g(v,t)$. In this section we present alternative choices of such  distribution guaranteeing the large time behaviour defined in \eqref{eq:bose-einstein}.

    \subsubsection{Smooth solutions of the nonlinear model}
    Let \(m<m_c\), where \(m_c\) denotes the critical mass. In this regime,
the mass constraint selects a parameter \(\lambda>0\) in
\eqref{eq:bose-einstein}, and the corresponding equilibrium profile is
smooth and bounded. For a regular solution, the choice \(g=f\) in the
numerical flux retains the full nonlinear drift. Its evaluation requires
a reconstruction of the evolving density between consecutive grid points.

Let \(f_j(t)\) denote the approximation of \(f(v_j,t)\), and let
\(S_{\Delta v}[f](\cdot,t)\) be the cubic spline interpolating the
nodal values, so that \(s_{\Delta v}[f](v_j,t)=f_j(t)\). Evaluating the resulting integral through a quadrature method we obtain the corresponding
weight \(\delta_{j+1/2}(t)\) from \eqref{eq:delta}. Since the spline
interpolates the numerical solution, the weights evolve with the density. This yields a closed nonlinear scheme for the nodal values
\(f_j(t)\). The accuracy of the drift approximation depends on both the spline
reconstruction and the quadrature rule.  
    
\begin{lemma}[Approximation of the drift]
\label{thm:reconstructed_drift}
Let us consider the computational domain \(\Omega\)  with a uniform grid of spacing
\(\Delta v\), and let \(I_j=[v_j,v_{j+1}]\). Assume that \(f\in C^4(\Omega)\). Let \(f_j\) denote the numerical
approximation of \(f(v_j)\), and set
\[
    e_{\Delta v}=\max_j |f_j-f(v_j)|.
\]
Let \(S_{\Delta v}f\) and \(s_{\Delta v}\) be the cubic splines
interpolating the exact values \(f(v_j)\) and the numerical values
\(f_j\), respectively, with the same choice of endpoint conditions.
Assume that the spline interpolation is uniformly stable in the
maximum norm and that
\[
    \|S_{\Delta v}f-f\|_{L^\infty(\Omega)}
    \leq C_S\,\Delta v^4\,\|f^{(4)}\|_{L^\infty(\Omega)}.
\]
Define
\[
    b(v)=v\bigl(1+f(v)^\alpha\bigr),
    \qquad
    b_{\Delta v}(v)=v\bigl(1+s_{\Delta v}(v)^\alpha\bigr).
\]
On each cell \(I_j\), consider a quadrature rule with nodes
\(v_{j,k}\in I_j\) and weights \(\omega_{j,k}\), exact on
polynomials of degree at most \(q-1\), where \(q\geq1\).
Assume that \(b\in C^q(\Omega)\) and that
\[
    \sum_{k=1}^{\ell}|\omega_{j,k}|\leq C_Q\,\Delta v.
\]
Define the exact and numerical drift coefficients by
\[
    \mathcal C_{j+1/2}
    =\frac{1}{\Delta v}\int_{I_j} b(v)\,\mathrm{d}v,
    \qquad
    \mathcal C^{\Delta v}_{j+1/2}
    =\frac{1}{\Delta v}
      \sum_{k=1}^{\ell}\omega_{j,k}\,b_{\Delta v}(v_{j,k}).
\]
Then there exists a constant \(K\), independent of \(j\) and
\(\Delta v\), such that
\begin{equation}
    \max_j
    |\mathcal C^{\Delta v}_{j+1/2}-\mathcal C_{j+1/2}|
    \leq K\bigl(e_{\Delta v}+\Delta v^4+\Delta v^q\bigr).
    \label{eq:reconstructed_drift_error}
\end{equation}
%Consequently, the corresponding coefficients \(\lambda_{j+1/2}=\Delta v\,\mathcal C_{j+1/2}/\sigma^2\) and 
%\(\lambda^{\Delta v}_{j+1/2}
%=\Delta v\,\mathcal %C^{\Delta %v}_{j+1/2}/\sigma^2\)
%satisfy
%\[
%    \max_j
%    |\lambda^{\Delta v}_{j+1/2}-\lambda_{j+1/2}|
%    \leq \frac{K\Delta v}{\sigma^2}
%    \bigl(e_{\Delta v}+\Delta v^4+\Delta v^q\bigr).
%\]
\end{lemma}

\begin{proof}
By spline stability and the interpolation estimate, we have
\[
    \|s_{\Delta v}-f\|_{L^\infty(I)}
    \leq \|s_{\Delta v}-S_{\Delta v}f\|_{L^\infty(I)}
       + \|S_{\Delta v}f-f\|_{L^\infty(I)}
    \leq C\bigl(e_{\Delta v}+\Delta v^4\bigr).
\]
Since \(r\mapsto r^\alpha\) is Lipschitz on
the prescribed range, the same bound holds for
\(\|b_{\Delta v}-b\|_{L^\infty(\Omega)}\). Hence, on each cell, we get
\[
\begin{aligned}
    |\mathcal C^{\Delta v}_{j+1/2}-\mathcal C_{j+1/2}|
    &\leq C_Q\|b_{\Delta v}-b\|_{L^\infty(I_j)}
    \\
    &\quad+
    \frac{1}{\Delta v}
    \left|
       \sum_{k=1}^{\ell}\omega_{j,k}\,b(v_{j,k})
       -\int_{I_j}b(v)\,\mathrm{d}v
    \right|.
\end{aligned}
\]
The quadrature rule integrates the Taylor polynomial of \(b\) at
\(v_j\) of degree \(q-1\) exactly. Applying the weight bound to
the Taylor remainder shows that the last term is bounded by
\(C\Delta v^q\|b^{(q)}\|_{L^\infty(I_j)}\). Taking the maximum
over \(j\) proves \eqref{eq:reconstructed_drift_error}.
\end{proof}

\begin{remark}
For any integer \(\alpha>0\) the highest order predicted by
the estimate for the interface drift is four. Indeed, on each cell
\(I_j\), the cubic spline \(s_{\Delta v}\) yields a polynomial
\(b_{\Delta v}(v)=v(1+s_{\Delta v}(v)^\alpha)\) of degree at most \(3\alpha+1\).
Hence, a Gauss--Legendre rule with
\(q\) nodes integrates \(b_{\Delta v}\) exactly whenever
\(2q-1\geq 3\alpha+1\). Under this condition 
\[
    \max_j
    |\mathcal C^{\Delta v}_{j+1/2}-\mathcal C_{j+1/2}|
    \leq K\bigl(e_{\Delta v}+\Delta v^4\bigr).
\] 
Consequently, if \(e_{\Delta v}=O(\Delta v^p)\), the error in the approximation of the drift is  \(O(\Delta v^{\min\{p,4\}})\).
\end{remark}
    \subsubsection{Linearised Model and Discrete Entropy Dissipation}

    The first strategy for evaluating the numerical weights of the previously introduced numerical scheme consists in employing the stationary distribution as the surrogate model
    \begin{equation}
        g(v,t)=f_\infty(v), \qquad t\ge0.
    \end{equation}
    Such formulation ensures that the entropic functional defined in Section 3.2 is dissipated in time at the discrete level. To prove such statement we begin by considering the following Lemma.
    
    \begin{lemma} \label{lemma:weights}
        With the surrogate choice of $g(v,t) = f_\infty(v)$, the numerical flux $\mathcal{F}_{j+1/2}$ may be written in the following form
        \begin{equation}
            \mathcal{F}_{j+1/2} = \frac{\sigma^2}{\Delta v} \frac{f_{\infty,j+1} f_{\infty,j}}{f_{\infty,j+1} - f_{\infty,j}} \log\left(\frac{f_{\infty,j+1}}{f_{\infty,j}}\right) \Big( \frac{f_{j+1}}{f_{\infty,j+1}} - \frac{f_j}{f_{\infty,j}} \Big)
        \end{equation}
    \end{lemma}
    \begin{proof}
        We begin by noticing that, with the choice $g(v,t) = f_\infty(v)$, the quantity $\lambda_{j+1/2}$ and the numerical weights $\delta_{j+1/2}$ can be explicitly written in terms of the stationary distribution. In particular, we have
        \begin{equation}
        \begin{aligned}                    
            \lambda_{j+1/2} &= \log(f_{\infty,j}) - \log(f_{\infty,j+1}), \\
            \delta_{j+1/2} &= \frac{f_{\infty,j+1}}{f_{\infty,j+1} - f_{\infty,j}} - \frac{1}{\log(f_{\infty,j+1}) - \log(f_{\infty,j})}.
        \end{aligned}    
        \end{equation}
        Replacing these expressions into the definition of the numerical flux given by Equation \eqref{eq:num_flux} reads
        \begin{equation}
            \mathcal{F}_{j+1/2} = \frac{\sigma^2}{\Delta v} \frac{f_{\infty,j+1} f_{\infty,j}}{f_{\infty,j+1} - f_{\infty,j}} \log\Big(\frac{f_{\infty,j+1}}{f_{\infty,j}}\Big) \Big( \frac{f_{j+1}}{f_{\infty,j+1}} - \frac{f_j}{f_{\infty,j}} \Big)
        \end{equation}
        which proves the statement of the Lemma.
    \end{proof}
    Using the previous Lemma we are able to prove the entropy dissipation property of the numerical scheme.

    \begin{theorem}
        By setting $g(v,t) = f_\infty(v)$ in the numerical flux, the numerical discretization satisfies the discrete entropy dissipation property
        \begin{equation}
            \frac{d}{dt} H_{\Delta v}(f|f_\infty) = - \mathcal{I}_{\Delta v}(f|f_\infty),
        \end{equation}
        where
        \begin{equation}\label{eq:discrete_entropy}
            H_{\Delta v}(f|f_\infty) = \sum_{j=0}^{N_v} \frac{(f_j - f_{\infty,j})^2}{f_{\infty,j}} \Delta v,
        \end{equation}
        and $\mathcal{I}_{\Delta v}(f|f_\infty)$ is the positive discrete dissipation functional
        \begin{equation}
            \mathcal{I}_{\Delta v}(f|f_\infty) = 2 \frac{\sigma^2}{\Delta v} \sum_{j=0}^{N_v} \frac{f_{\infty,j+1} f_{\infty,j}}{f_{\infty,j+1} - f_{\infty,j}} \, \log\left(\frac{f_{\infty,j+1}}{f_{\infty,j}}\right) \, \Big[ \frac{f_{j+1}}{f_{\infty,j+1}} - \frac{f_j}{f_{\infty,j}} \Big]^2 \geq 0.
        \end{equation}        
    \end{theorem}
    \begin{proof}
        Consider the discrete entropy
        \begin{equation}                    
            H_{\Delta v}(f|f_\infty) = \sum_{j=0}^{N_v} \frac{(f_j - f_{\infty,j})^2}{f_{\infty,j}} \Delta v
        \end{equation}
        Differentiating with respect to time yields
        \begin{equation}
        \begin{aligned}
            \frac{d}{dt} H_{\Delta v} (f|f_\infty) &= \Delta v \sum_{j=0}^{N_v} 2 \frac{(f_j - f_{\infty,j})}{f_{\infty,j}} \frac{df_j}{dt} \\
            &= 2 \Delta v \sum_{j=0}^{N_v} \frac{(f_j - f_{\infty,j})}{f_{\infty,j}} \frac{(\mathcal{F}_{j+1/2} - \mathcal{F}_{j-1/2})}{\Delta v}
        \end{aligned}
        \end{equation}
        Using the no flux boundary condition $\mathcal{F}_{N+1/2} = \mathcal{F}_{-1/2} = 0$, summation by parts gives
        \begin{equation}
            \frac{d}{dt} H_{\Delta v} (f|f_\infty) = 2 \sum_{j=0}^{N_v} \left[ \frac{f_j}{f_{\infty,j}} - \frac{f_{j+1}}{f_{\infty,j+1}} \right] \mathcal{F}_{j+1/2}
        \end{equation}
        Using the results in Lemma \ref{lemma:weights}, we obtain
        \begin{equation}          
            \frac{d}{dt} H_{\Delta v} (f|f_\infty) = -2 \frac{\sigma^2}{\Delta v} \sum_{j=0}^{N_v} \frac{f_{\infty,j+1} f_{\infty,j}}{f_{\infty,j+1} - f_{\infty,j}} \, \log\left(\frac{f_{\infty,j+1}}{f_{\infty,j}}\right) \, \left[ \frac{f_{j+1}}{f_{\infty,j+1}} - \frac{f_j}{f_{\infty,j}} \right]^2 \le 0
        \end{equation}
        since the function $\frac{\log(x/y)}{(x-y)}$ is positive for all $x, y > 0$ and $f_\infty>0$. 
    \end{proof}
    
    This indeed shows that such numerical formulation preserves the entropy dissipation property. Nevertheless, such a choice is not suitable in the  regime $\alpha\le 2/d$ and $\lambda = 0$, where the stationary distribution becomes not integrable. 
    %For this reason we present the following alternative approach. 

    \subsubsection{Hybrid Particle-based Approach} \label{sec:hybrid_scheme}

    A different strategy is required in the subcritical regime $\alpha \le 2/d$. In this case, the stationary profile \eqref{eq:bose-einstein} is not integrable if  $\lambda = 0$ near the origin and hence cannot serve as a surrogate distribution in the numerical flux. This is consistent with the absence of a finite critical mass and, hence, of condensate formation. To overcome this difficulty, we introduce a hybrid particle-based approach in which the surrogate distribution is reconstructed from a system of interacting particles. 
    
    We first recall the McKean--Vlasov process underlying this particle approximation. Consider the particle system \eqref{eq:SDE}. Its nonlinearity arises from the drift, in which each particle interacts with the regularized empirical density evaluated at its own position. This interaction strengthens the confinement towards the origin in regions of high density. Following propagation of chaos arguments for moderately interacting particle systems, as $N \to \infty$ and $\varepsilon = \varepsilon(N) \to 0$ at a suitable rate, each particle $V_i$ is expected to converge to the solution $\overline{V}_i$ of the McKean--Vlasov equation
    \begin{equation}\label{eq:MKV}
        d\overline{V}_i(t) = -\overline{V}_i(t)\bigl(1 + [f_t(\overline{V}_i(t))]^{\alpha}\bigr)\,dt + \sqrt{2\sigma^2}\,dW_i(t),
    \end{equation}
    driven by the same independent standard Wiener processes $W_i$, where $f_t(\cdot)$ denotes the density of $\mathrm{Law}(\overline{V}_i(t))$. By It\^o's formula, $f_t$ solves the generalized Kaniadakis--Quarati equation \eqref{eq:FP}. Therefore, given a suitable approximation of $f_t$, we can compute the evolution of the particle system whose evolution is dictated by the McKean-Vlasov type dynamics. 
    In particular, we can obtain a numerical approximation of the associated Law by employing the previously introduced finite difference scheme. In order to compute the associated weights of such scheme we choose the surrogate distribution $g(v,t)$ as the expected particle density, which is approximated via a Monte Carlo average over multiple independent realizations of the particle system. More precisely, we define
    \begin{equation}\label{eq:surrogate_hybrid}
        g(v,t)
        =
\mathbb{E}\!\left[f_{\varepsilon}^N(v,t)\right]
        \approx
        \frac{1}{M}
        \sum_{m=1}^{M}
        f_{\varepsilon}^{N,(m)}(v,t),
    \end{equation}
    where $f_{\varepsilon}^{N,(m)}(v,t)$ denotes the regularized empirical distribution associated with the $m$-th independent realization of the particle system. The ensemble average therefore provides a Monte Carlo approximation of the expected particle density and is used as the surrogate $g(v,t)$ in the computation of the numerical weights.

    At the same time, the particle dynamics are coupled with the grid-based numerical solution. Using an Euler-Maruyama discretization, the particles are evolved according to
    \begin{equation}
        V_i^{n+1}
        =
        V_i^n
        -
        V_i^n
        \left(
            1+{\left[f_{j}^n(V_i^n)\right]}^\alpha
        \right)\Delta t_n
        +
        \sqrt{2\sigma^2\Delta t_n}\,\xi_i^n,
    \end{equation}
    where $f_{j}^n$ denotes the grid-based approximation of the distribution at time $t^n$. Since $f_{j}^n$ is only available at the grid points, its value at the particle position $V_i^n$ is evaluated using a nearest-grid-point procedure. More precisely, each particle is associated with the grid point closest to its current position, and the corresponding value of $f_{j}^n$ is used in the evaluation of the nonlinear drift.

    The resulting coupling is bidirectional. On the one hand, the grid-based density $f_{j}^n$ determines the nonlinear drift governing the evolution of the particles. On the other hand, the ensemble of particle realizations determines the surrogate distribution $g(v,t)$ used to compute the numerical weights of the grid-based scheme. The particle and grid-based solutions are therefore advanced simultaneously and continuously exchange information within a single hybrid framework.

    To evolve the two components using a common time discretization while accounting for the stability restrictions of both schemes, we introduce an adaptive time step of the form
    \begin{equation}\label{eq:time_step_restriction}
        \Delta t_n
        =
        \min\left\{
            \frac{1}{\max_i \Big\{ |V_i^n| \left(1 + \left[ f_{j}^n(V_{i}^{n}) \right]^\alpha \right) \Big\}},
            \widetilde{\Delta t}
        \right\},
    \end{equation}
    where $\widetilde{\Delta t}$ denotes the time-step restriction associated with the CFL condition of the grid-based numerical scheme, for more detail we point the interested reader to \cite{PZ}, while the first term inside the minimum corresponds to the restriction associated with the particle dynamics such that we ensure stability of the particle evolution. For more details on this last restriction, we refer to the numerical section presented in the work \cite{FPZ}.
    The detailed algorithmic implementation of this hybrid particle-grid scheme is presented in Algorithm \ref{alg:hybrid}.

    \begin{algorithm}
    \caption{Hybrid Particle-Grid Scheme}
    \label{alg:hybrid}
    \begin{algorithmic}[1]
        \State Set final time $T$ and initial $\Delta t_0$.
        \State Introduce the spatial grid $\{v_j\}_{j=0}^{N_v}$ for the grid-based density $f_{j}^n$.
        \State Sample $M$ independent realizations of initial particle positions $\{V_i^0\}_{i=1}^{N_p}$ from a given initial distribution $f_0$.
        \For{each time step $n = 0, 1, \dots$}
            \State Compute the surrogate distribution $g(v,t^n)$ from the particle ensemble using a Monte Carlo average over the $M$ independent realizations defined by Equation \eqref{eq:surrogate_hybrid}.
            \State Evolve the grid-based density $f_{j}^n$ using the finite difference scheme with weights determined by $g(v,t^n)$ 
            \begin{equation}
                \lambda_{j+1/2}^n = \frac{1}{\sigma^2}\int_{v_j}^{v_{j+1}} v(1+g(v,t^n)^\alpha) \, dv
            \end{equation}
            
            \State Update particle positions $\{V_i^{n+1}\}_{i=1}^{M \times N_p}$ using the nonlinear drift determined by $f_{j}^n$.
            \begin{equation}
                V_i^{n+1}
                =
                V_i^n
                -
                V_i^n
                \left(
                    1+\left[f_{j}^n(V_i^n)\right]^\alpha
                \right)\Delta t_n
                +
                \sqrt{2\sigma^2\Delta t_n}\,\xi_i^n,
            \end{equation}  
            \State Compute the next time-step $\Delta t_{n+1}$ using the restriction \eqref{eq:time_step_restriction}.
        \EndFor
    \end{algorithmic}
    \end{algorithm}

    \section{Numerical Results}

    In this section, we present a series of numerical results to demonstrate the performance of the proposed numerical sceheme. We first focus on the stationary surrogate distribution where we exploit the knowledge of the analytical steady states to construct an appropriate surrogate as $g(v,t) = f^{\infty}(v)$ in the numerical flux. We perform different numerical test in a one and two dimensional setting to assess the accuracy and efficiency of the method. In particular, we demostrate how the method is able to capture the asymptotic distribution and the dissipation of the entropy functional introduced in the previous sections. Furthermore, we investigate the time dependendancy of the error with respect to different quadrature strategies in the computation of the numerical weights.

    Moreover, we demostrate the purely particle based approach and the hybrid scheme in capturing the dynamics of the system. In particular, we compare their performance in terms of accuracy and show that coupling the particle scheme with the numerical grid-based discretization enhances the overall accuracy and efficiency of the method in comparison to the purely particle based approach. This approach allows us to approximate the stationary solution in the subcritical case ($\alpha \leq 2/d$) even when the steady-state profile becomes unbounded and thus the previos approach renders ineffective. We also investigate the impact of different quadrature strategies on the accuracy of the numerical weights and the resulting error in the long-time behavior of the system.

    \subsection{Test 1: Linearised model}

    In this first set of tests we focus on the supercritical regime ($\alpha > 2/d$) where the analytical expression of the steady state is known and thus can be used as a surrogate distribution. We first focus on a one-dimensional setting where we compute the long-time evolution of the system for the two following cases: $m_0<m_c$ and $m_0=m_c$, where $m_0$ is the initial mass and $m_c$ is the critical mass. As initial condition we set:
    \begin{equation}\label{eq:ini_1d}
        f_0(v) = K \Big\{ e^{-30(v-0.5)^2} + e^{-30(v+0.5)^2} \Big\}
    \end{equation}
    \begin{figure}
        \centering

        % Top: 3D solution
        \begin{subfigure}{\textwidth}
            \centering
            \includegraphics[width=0.6\textwidth]{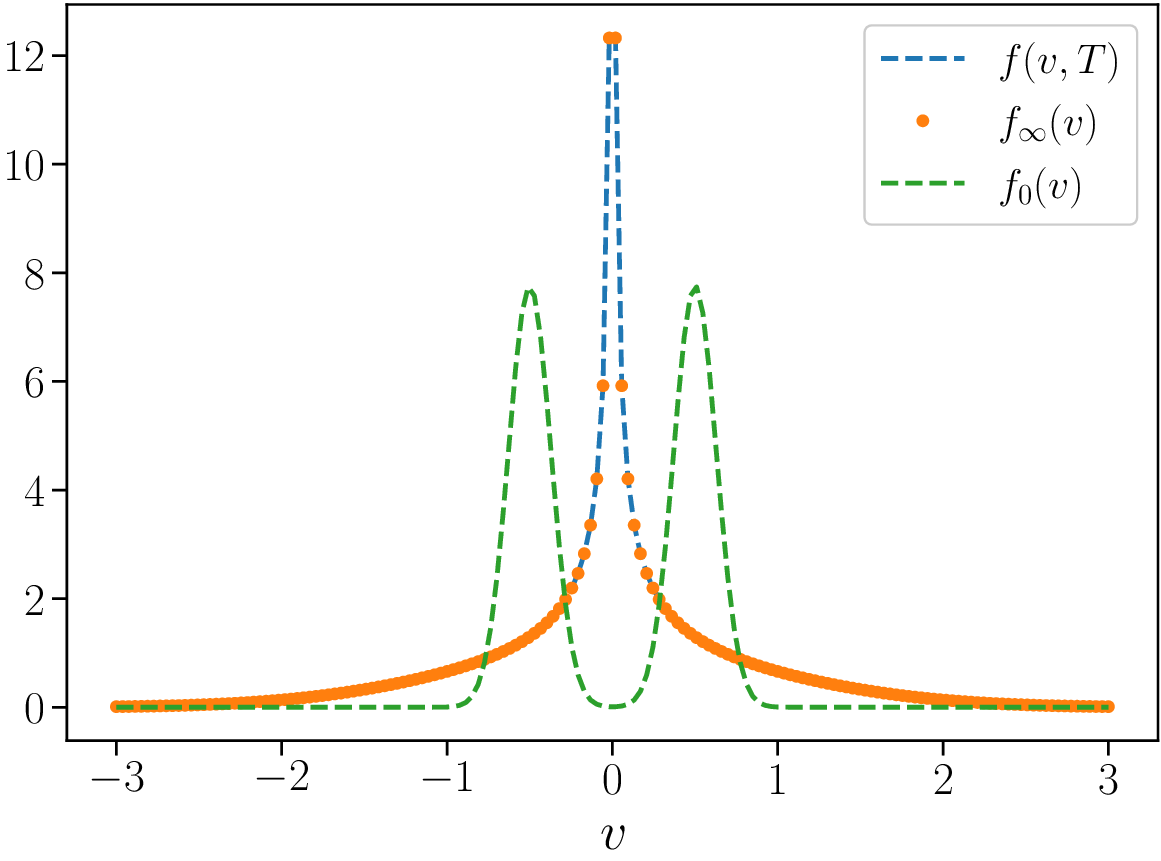}
            \caption*{}        
        \end{subfigure}

        % Bottom left: x marginal
        \begin{subfigure}{0.49\textwidth}
            \centering
            \includegraphics[width=\textwidth]{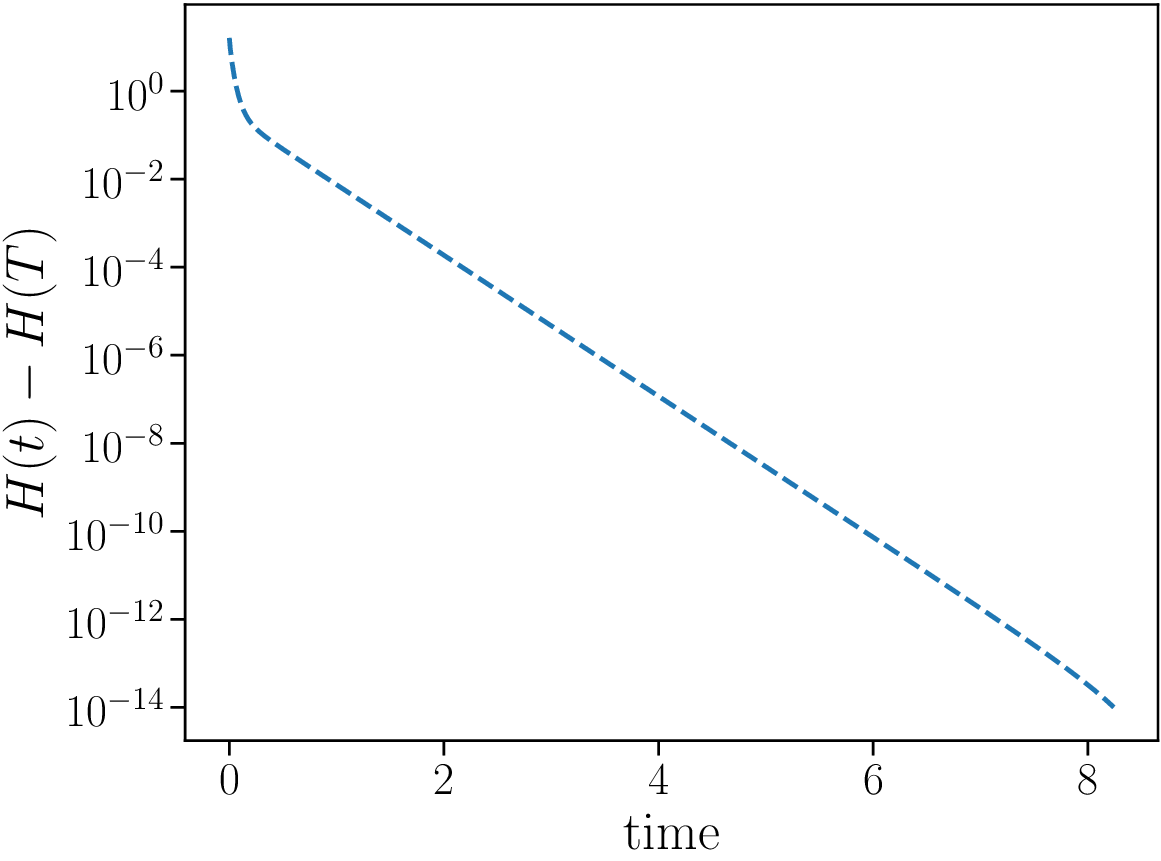}
            \caption*{}
        \end{subfigure}
        \hfill
        % Bottom right: y marginal
        \begin{subfigure}{0.49\textwidth}
            \centering
            \includegraphics[width=\textwidth]{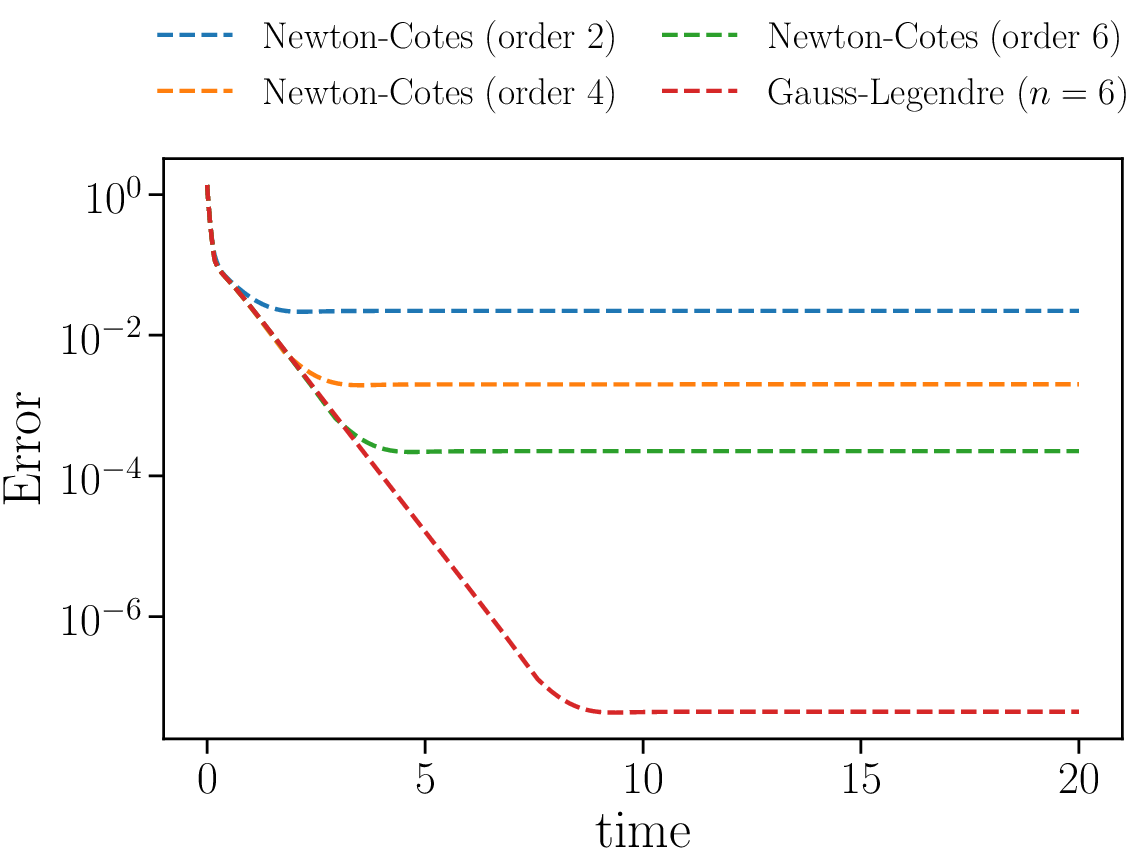}
            \caption*{}
        \end{subfigure}

        \caption{Numerical solution for the one dimensional setting in the superlinear regime with $\alpha=3$ and $\lambda=0$. We set $\Delta t = \Delta v^2/4$ up to time $T=20$ with $N_v=320$ grid points. 
            \textbf{Top:} We display the initial condition and the asymptotic numerical solution in contrast with the expected stationary solution. This shows how the scheme is able to correctly capture the aymptotic profile. \textbf{Left:} We plot the evolution of the discrete entropic functional given by \eqref{eq:discrete_entropy}. Indeed this shows that the scheme dissipates such entropy functional. \textbf{Right:} We show the evolution of the $L1$-norm between the numerical and the expected stationary solution. In the presence of the singularity the scheme is still able to correctly approximate the solution.
            }
        
        \label{fig:1d_superlinear}
    \end{figure}
    where $K$ is a normalization constant. To ensure the superlinear regime, we set $\alpha = 3$ and we take the superlinear regime by setting $\lambda = 0$.
    For the computation of the numerical weights defined in Equation~\eqref{lambdas}, we consider different numerical quadrature rules. In particular, we employ Newton-Cotes formulas of orders $2$, $4$, and $6$, as well as Gauss-Legendre quadrature. In these tests, we fix the number of grid points to $N_v=320$ and set $\Delta t=\Delta v^2/4$. 
    Figure~\ref{fig:1d_superlinear} shows the initial condition given by \eqref{eq:ini_1d} and the asymptotic distribution obtained with a Gauss-Legendre quadrature rule compared with the analytical steady state. We can observe that the scheme correctly captures the asymptotc profile. Moreover, we observe the dissipation of the numerical entropy as given by \eqref{eq:discrete_entropy} which indeed shows the expected decay over time of such entropic functional. Finally, we observe the long-time behavior of the error with respect to different quadrature strategies. The accuracy of the scheme is thus given by the accuracy with which the numerical weights are integrated. In the presence of the singular behavior we obtain the order of convergece with respect to a reference solution, shown in Table \ref{ofc:crit}. The presence of the singularity in the steady-state profile affects the convergence rate of the numerical scheme to order one.

    \begin{table}
        \centering
        \caption{Order of convergence for the different quadrature methods
        using Explicit Euler (left) and RK4 (right), with $N_v=320$
        as the reference solution and $N_v=40,80$ as coarse grids,
        for $\alpha=3$, $\sigma^2=1$ and $\lambda=0$.}
        \label{ofc:crit}
        \begin{tabular}{c|cccc|cccc}
            \hline
            Time (T) & \multicolumn{4}{c|}{Euler}
                    & \multicolumn{4}{c}{RK4} \\
            \cline{2-9}
            & 2 & 4 & 6 & G & 2 & 4 & 6 & G \\
            \hline
            T = 1  & 1.3079 & 1.3487 & 1.3439 & 1.3432
                & 1.3076 & 1.3486 & 1.3438 & 1.3431 \\
            T = 5  & 1.2316 & 1.2742 & 1.2692 & 1.2686
                & 1.2316 & 1.2742 & 1.2692 & 1.2686 \\
            T = 10 & 1.2316 & 1.2742 & 1.2692 & 1.2686
                & 1.2316 & 1.2741 & 1.2692 & 1.2686 \\
            T = 15 & 1.2316 & 1.2742 & 1.2692 & 1.2686
                & 1.2316 & 1.2741 & 1.2692 & 1.2686 \\
            T = 20 & 1.2316 & 1.2742 & 1.2692 & 1.2686
                & 1.2316 & 1.2741 & 1.2692 & 1.2686 \\
        \end{tabular}
    \end{table}

    \begin{figure}
        \centering

        % Top: 3D solution
        \begin{subfigure}{\textwidth}
            \centering
            \includegraphics[width=0.85\textwidth]{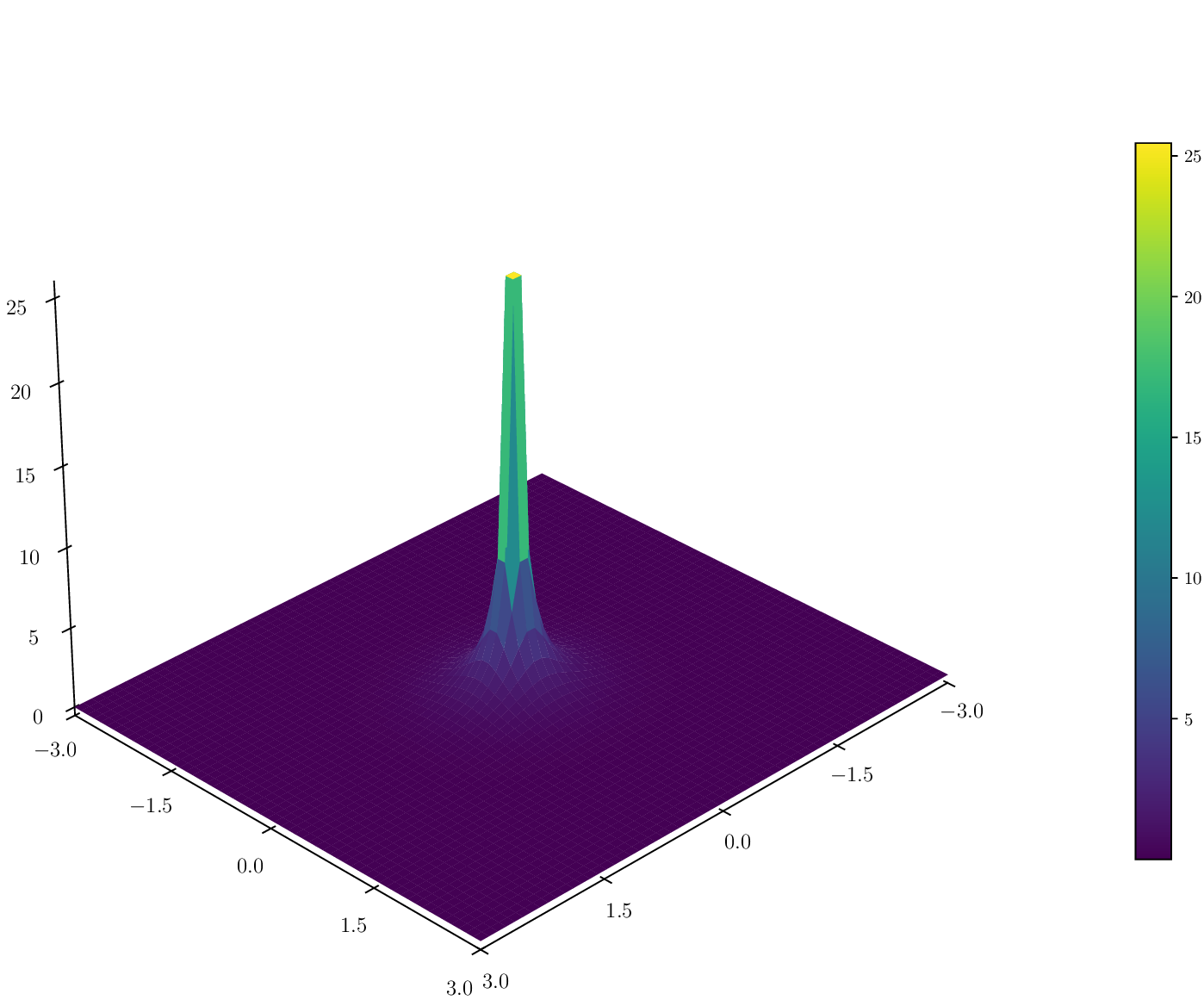}
            \caption*{}        
        \end{subfigure}

        % Bottom left: x marginal
        \begin{subfigure}{0.49\textwidth}
            \centering
            \includegraphics[width=\textwidth]{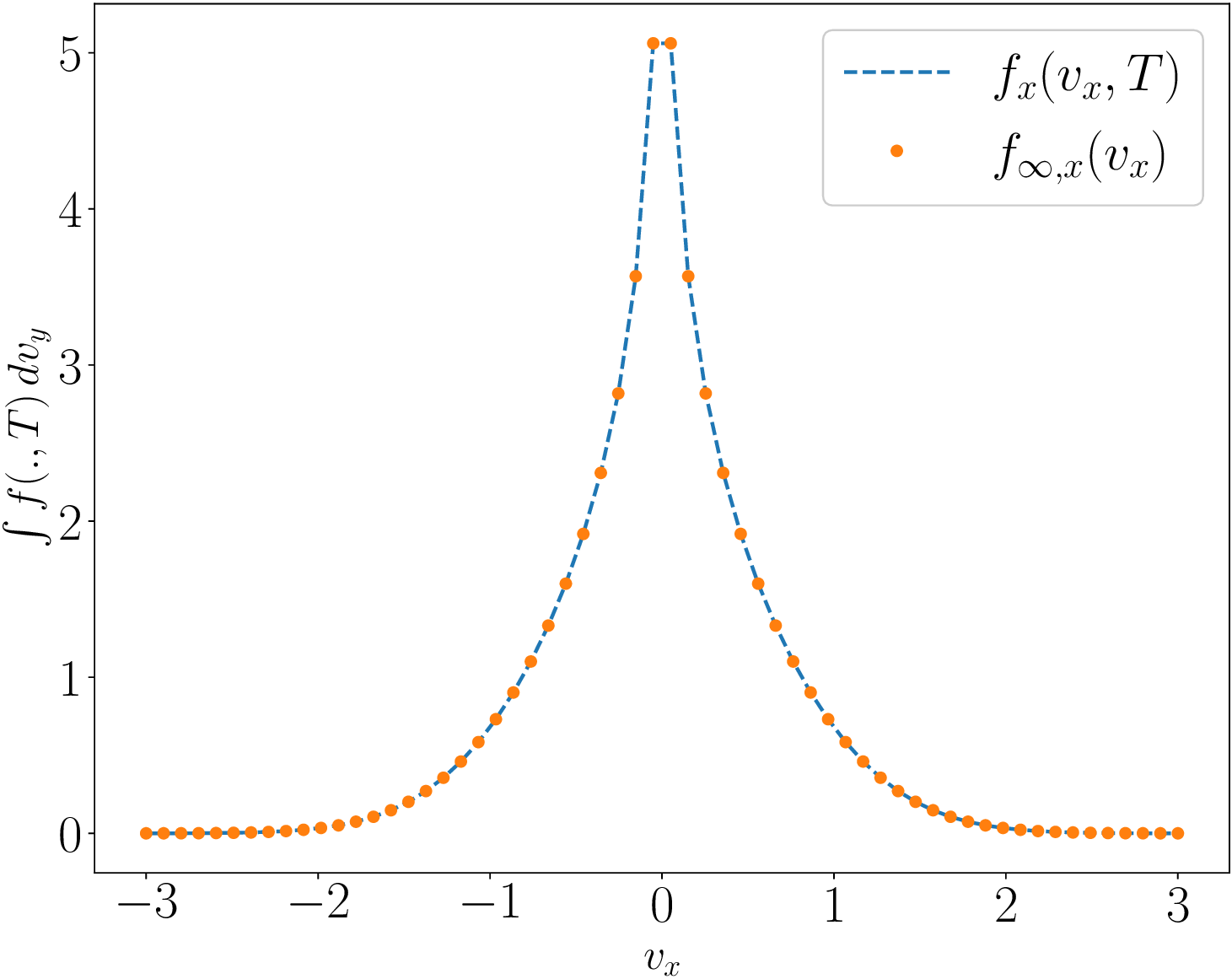}
            \caption*{}
        \end{subfigure}
        \hfill
        % Bottom right: y marginal
        \begin{subfigure}{0.49\textwidth}
            \centering
            \includegraphics[width=\textwidth]{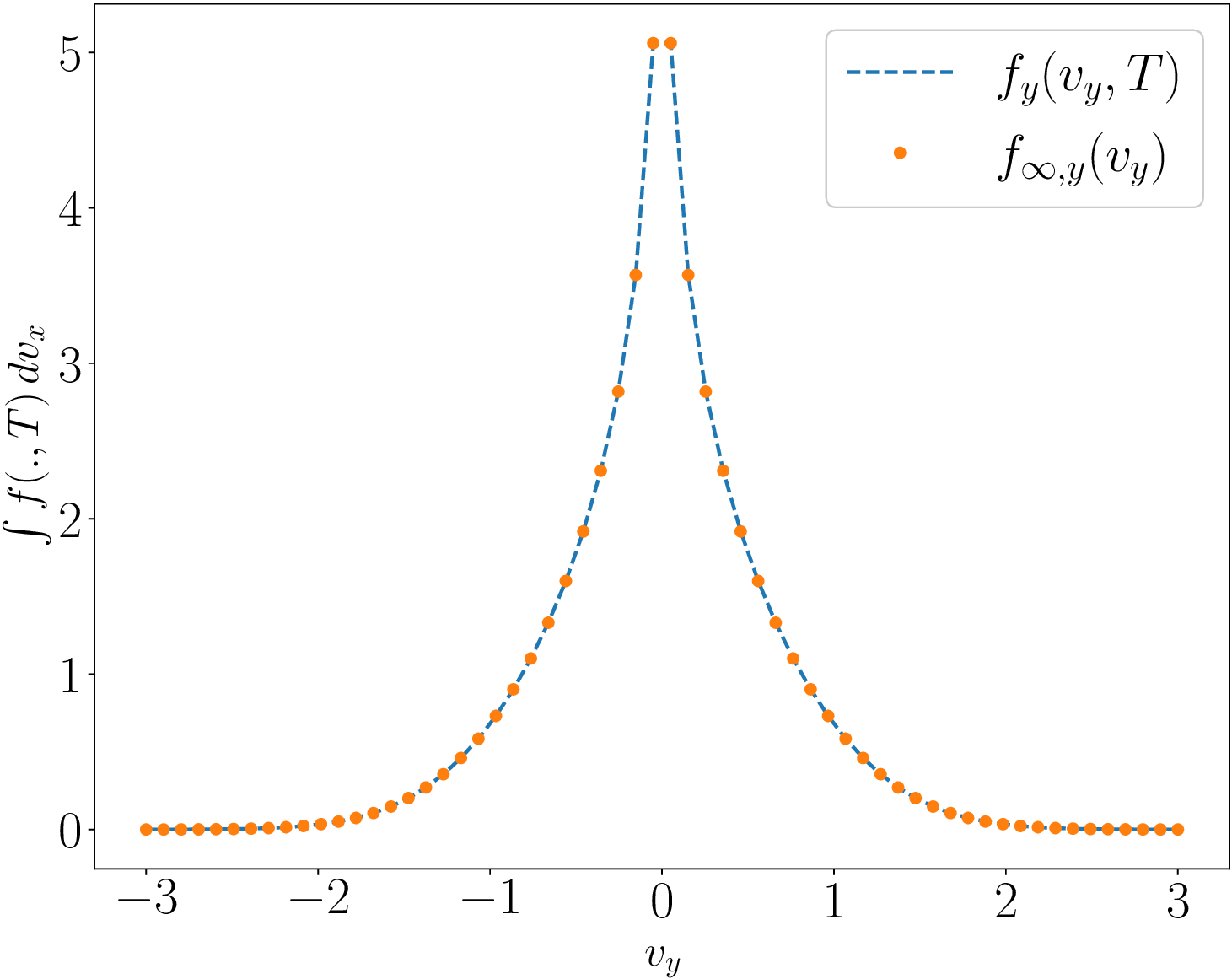}
            \caption*{}
        \end{subfigure}

        \caption{
            Numerical solution of the two-dimensional problem and corresponding marginal distributions for $\alpha=2$, $\sigma^2 = 1$, $N_{v_x}=N_{v_y}=40$, $T=20$, and $\lambda=0$. In this case, the superlinear condition is $\alpha>1$ thus the scheme is able to also capture singular behavior in a two-dimensional setting.
        }
        \label{fig:2d_solution}
    \end{figure}

    Moving on, we extend the proposed numerical framework to a two-dimensional spatial domain. In Figure~\ref{fig:2d_solution}, we show the numerical solution of the two-dimensional problem together with the corresponding marginal distributions for a critical value of the initial mass. For this experiment, we consider a computational grid with $N_{v_x}=40$ and $N_{v_y}=40$, set $\alpha=2$, $\sigma^2 = 1$, and evolve the solution up to the final time $T=20$ with the following initial condition
    \begin{equation}
        f_0(v_x,v_y)
        =
        K\exp\left\{-\frac{1}{2}(v_x^2+v_y^2)\right\}.
    \end{equation}    
    
    The time step is chosen according to the following condition:

    \begin{equation}
        \Delta t = \min\left(\frac{\Delta v_x^2}{2}, \frac{\Delta v_y^2}{2}\right).
    \end{equation}
    \begin{figure}
        \centering

        \begin{subfigure}[t]{0.49\textwidth}
            \centering
            \includegraphics[width=\linewidth]{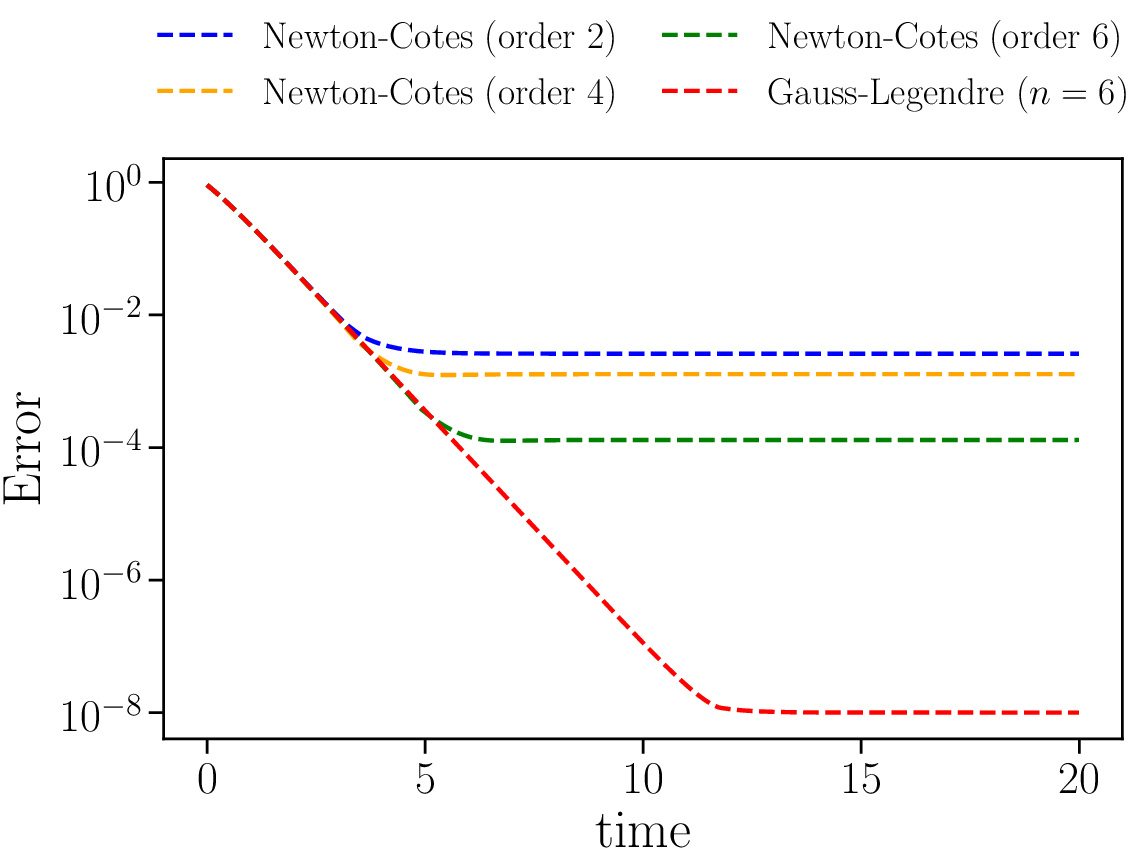}
            \caption*{}
        \end{subfigure}
        \hfill
        \begin{subfigure}[t]{0.49\textwidth}
            \centering
            \includegraphics[width=\linewidth]{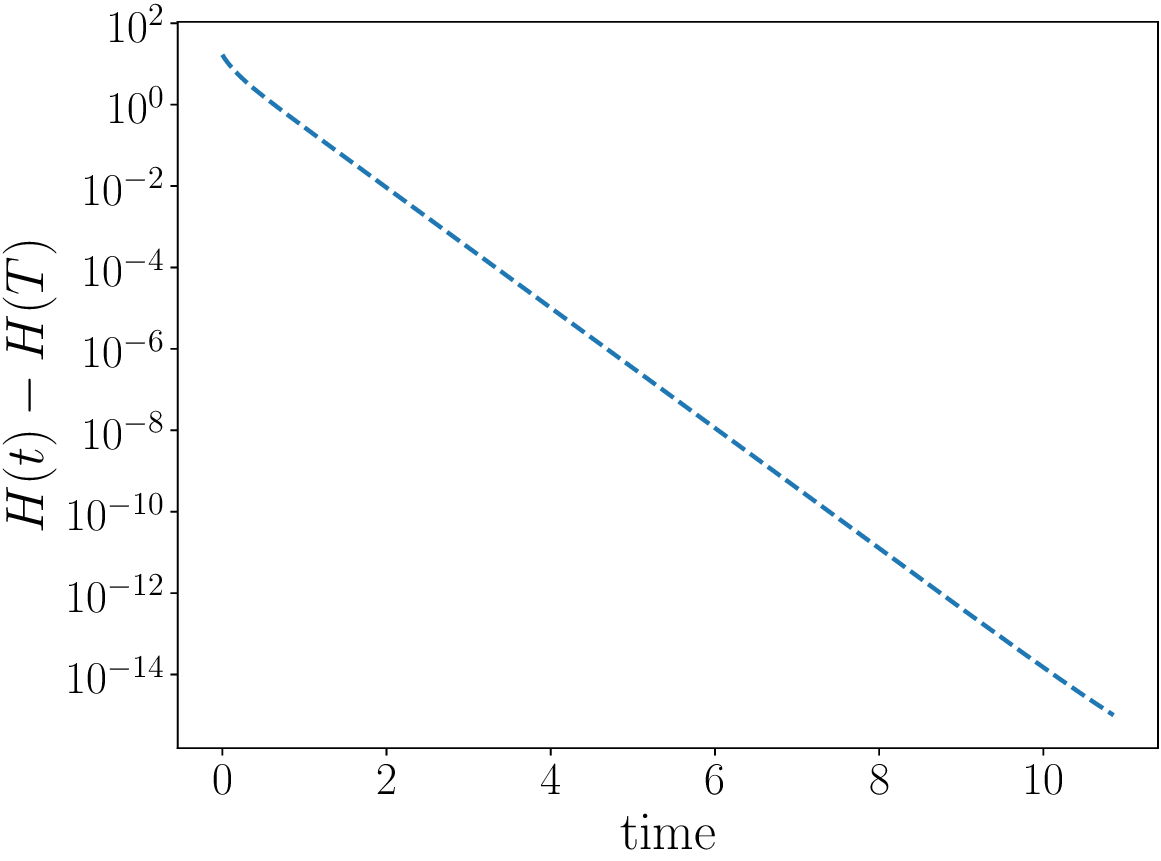}
            \caption*{}
        \end{subfigure}

        \caption{
            Error evolution and entropy dissipation for the two-dimensional KQ model with $\alpha=2$, $\sigma^2 = 1$, $N_{v_x}=N_{v_y}=40$, $T=20$, and $\lambda=0$. Also in this case, the numerical method accurately captures the singular behavior of the solution while preserving the monotonic decay of the entropy.
        }
        \label{fig:error_entropy_2d}
    \end{figure}
    
    \begin{table}
        \centering
        \caption{Observed order of convergence for the two-dimensional
        KQ model using different quadrature methods, with $\alpha=2$,
        $\sigma^2=1$, $N_{v_x}=N_{v_y}=40$, $T=20$, and $\lambda=0$.}
        \label{ofc:2d}
        \begin{tabular}{c|cccc|cccc}
            \hline
            Time (T) & \multicolumn{4}{c|}{Euler}
                    & \multicolumn{4}{c}{RK4} \\
            \cline{2-9}
            & 2 & 4 & 6 & G & 2 & 4 & 6 & G \\
            \hline
            T = 1  & 1.0872 & 1.0999 & 1.1035 & 1.1039
                & 1.0872 & 1.0999 & 1.1035 & 1.1039 \\
            T = 5  & 1.0874 & 1.1001 & 1.1037 & 1.1041
                & 1.0874 & 1.1001 & 1.1037 & 1.1041 \\
            T = 10 & 1.0874 & 1.1001 & 1.7265 & 1.1041
                & 1.0874 & 1.1001 & 1.1037 & 1.1041 \\
            T = 15 & 1.0874 & 1.1001 & 1.7265 & 1.1041
                & 1.0874 & 1.1001 & 1.1037 & 1.1041 \\
            T = 20 & 1.0874 & 1.1001 & 1.7265 & 1.1041
                & 1.0874 & 1.1001 & 1.1037 & 1.1041 \\
        \end{tabular}
    \end{table}
    Using the same integration quadratures, we study the error evolution and entropy dissipation for the two-dimensional KQ model shown in Figure \ref{fig:error_entropy_2d}. Again we observe the monotonic decay of entropy as expected and the error decay in time for the different integration quadratures employed. 

    Finally, in Table \ref{ofc:2d}, we present the observed convergence orders for the two-dimensional KQ model using different quadrature methods for a critical value of the initial mass $M_c$ with respect to a reference solution computed on a reference grid of $N_{v_x} = N_{v_y} = 1280$ points and two refined grids with $N_{v_x} = N_{v_y} = 640$ and $N_{v_x} = N_{v_y} = 320$ points. Similarly to the one-dimensional case, the order of convergence of the method in the presence of the singular behavior is equal to 1 as expected for all quadrature methods employed.

    Last but not least, we further extend our numerical scheme to a three-dimensional setting. In this case the supercritical condition is given for $\alpha > 2/3$. We set $N_{v_x} = N_{v_y} = N_{v_z} = 60$ with $\alpha = 1$ and $\lambda = 0.0$. The time step is set as:
    \begin{equation}\label{eq:dt_3D}
        \Delta t = \min \big( \frac{\Delta v_x^2}{4}, \frac{\Delta v_y^2}{4}, \frac{\Delta v_z^2}{4} \big).
    \end{equation}
    \begin{figure}
        \centering
        \includegraphics[width=\textwidth]{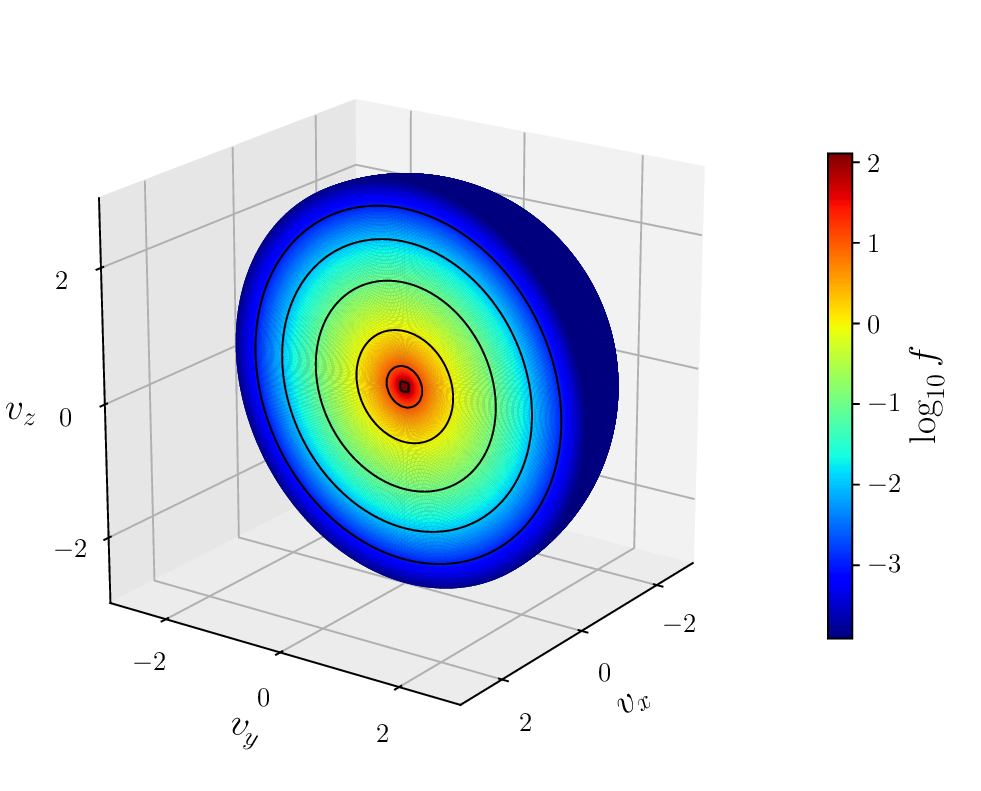}\\[1ex]
        \includegraphics[width=0.325\textwidth]{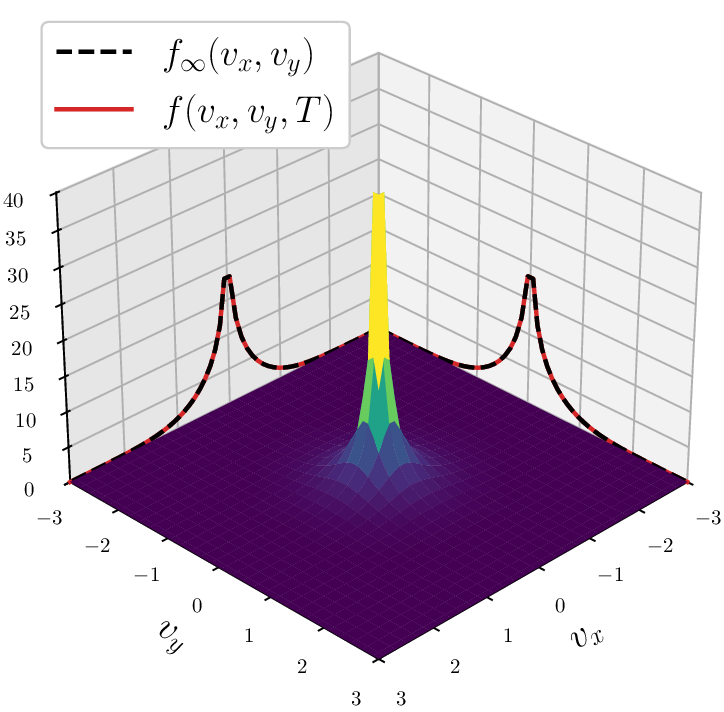}
        \includegraphics[width=0.325\textwidth]{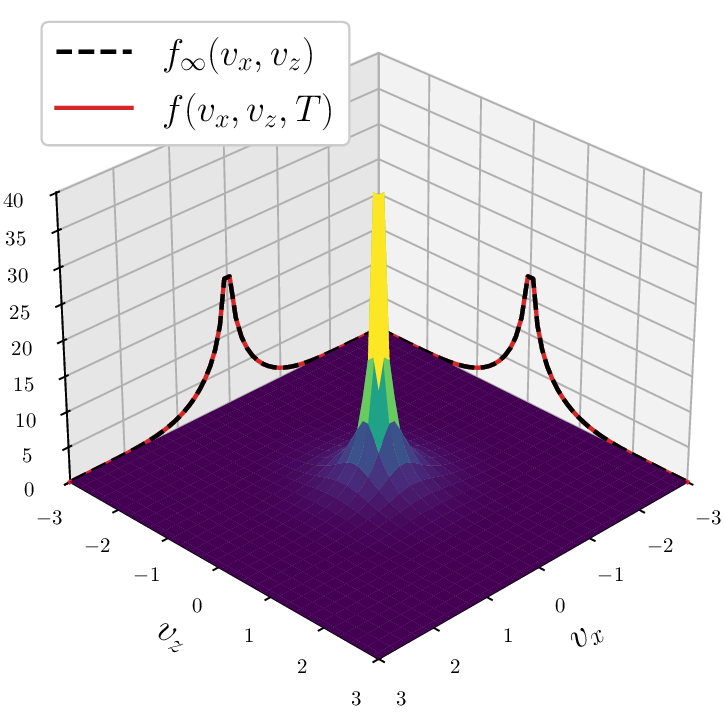}
        \includegraphics[width=0.325\textwidth]{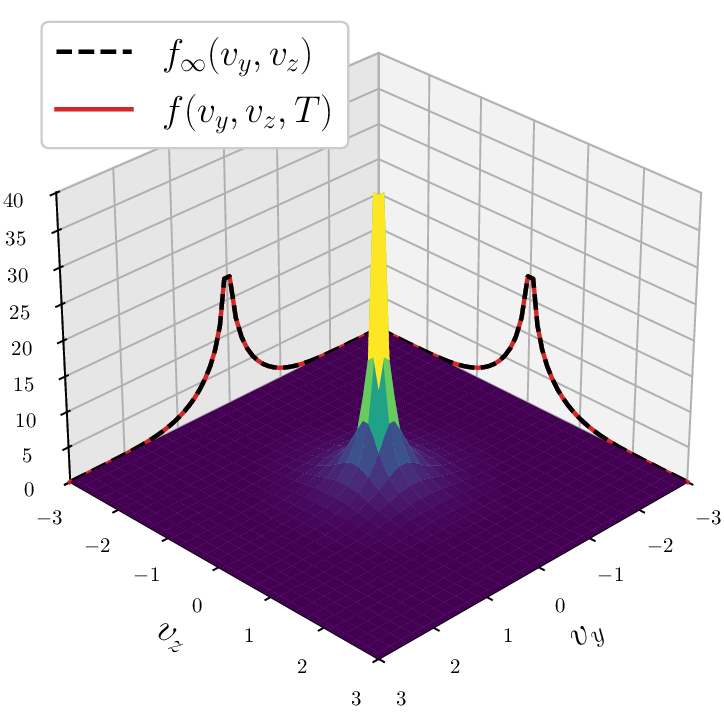}
        \caption{Numerical solutions for the three-dimensional linearized model at the final time $T=20$. \textbf{Top}: Radial slice of the asymptotic numerical solution. \textbf{Bottom}: In each panel we show the two-dimensional marginal distributions obtained by integrating over each variable and compare the respective one dimensional marginal distribution to the expected stationary marginal solutions. We set $N_{v_x} = N_{v_y} = N_{v_z} = 60$ with $\alpha = 1$ and $\lambda = 0$. The time step is chosen according to \eqref{eq:dt_3D}.}
        \label{fig:3D_solution}
    \end{figure}
    % \end{figure}
    In Figure \ref{fig:3D_solution}, we present the following marginal distributions:
    \begin{equation}
        f_z = \int_{\mathbb{R}} f(v_x,v_y,v_z) \, dv_z, \quad
        f_y = \int_{\mathbb{R}} f(v_x,v_y,v_z) \, dv_y, \quad
        f_x = \int_{\mathbb{R}} f(v_x,v_y,v_z) \, dv_x.
    \end{equation}
    \begin{figure}
        \centering

        \begin{subfigure}[t]{0.49\textwidth}
            \centering
            \includegraphics[width=\linewidth]{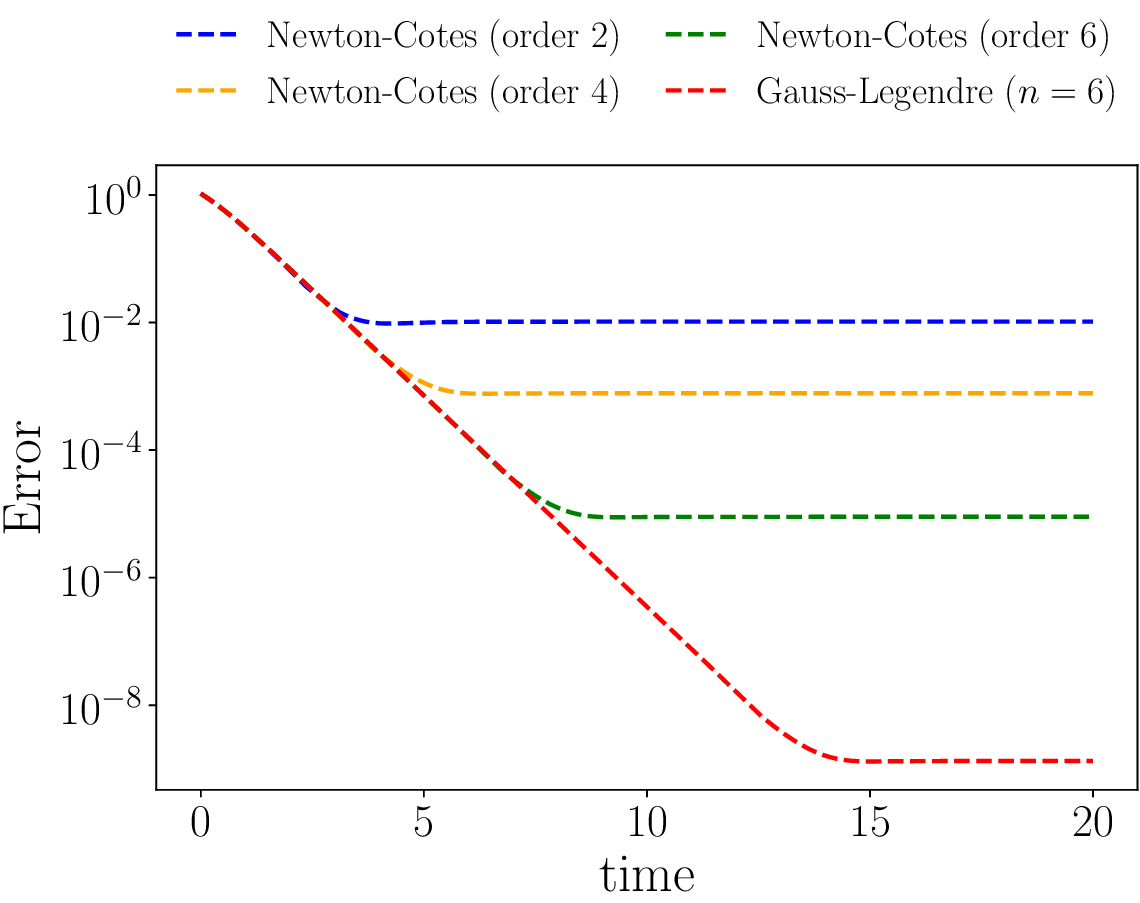}
            \caption*{}
        \end{subfigure}
        \hfill
        \begin{subfigure}[t]{0.49\textwidth}
            \centering
            \includegraphics[width=\linewidth]{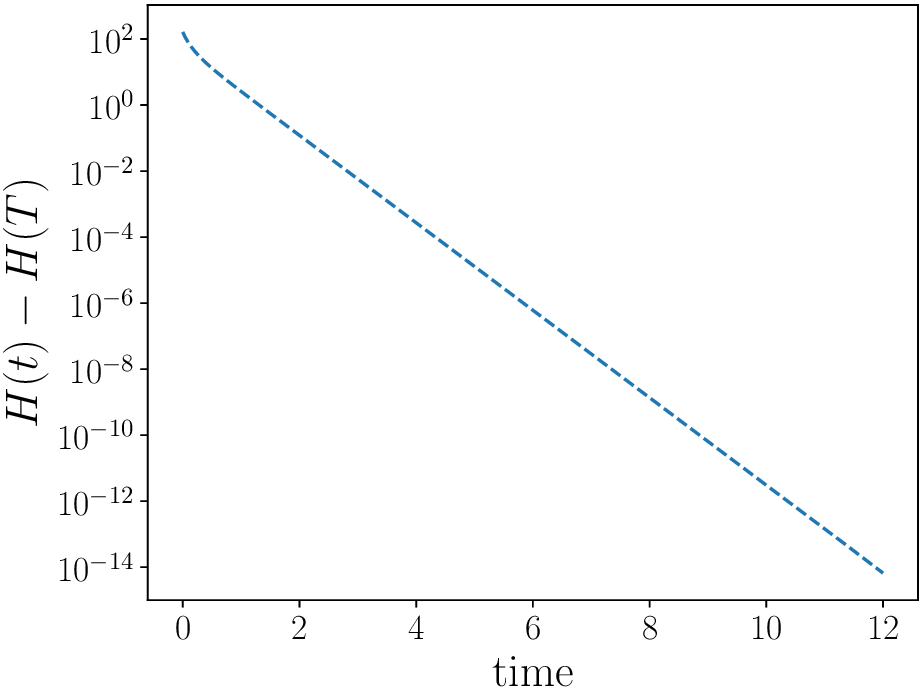}
            \caption*{}
        \end{subfigure}

        \caption{
            Error evolution and entropy dissipation for the three-dimensional KQ model with $\alpha=2$, $\sigma^2 = 1$, $N_{v_x}=N_{v_y}=40$, $T=20$, and $\lambda=0$. Also in this case, the numerical method accurately captures the singular behavior of the solution while preserving the monotonic decay of the entropy.
        }
        \label{fig:error_entropy_3d}
    \end{figure}
    For each two dimensional marginal distribution, we further integrate in the corresponding variable to obtain the one-dimensional marginals and compare each of them with the analytical solution. As expected, even in this high dimensional scenario, the numerical scheme is able to accurately capture the asymptotic behavior of the solution. Furthermore, in Figure \ref{fig:error_entropy_3d} we plot the evolution of the error over time and the entropy dissipation as given by the functional for the linearized model. The error evolution behaves exactly as in the lower dimensional setting. The last experiment shows that the entropy is dissipated even in this three-dimensional setting.
    
    \subsection{Test 2: Full model with subcritical mass}

    For the subcritical regime, where the solution remains regular, we may use the full model and reconstruct the solution from its nodal values without the need for a separate surrogate. This allows us to accurately capture the dynamics of the system as the solution evolves over time. In this test we chose a spline interpolation where the solution is reconstructed between two consecutive nodal points using a third order polynomial. Although there exists a vast literature on this type of reconstruction technique, we point the interested reader to \cite{MM} for further details. 
    The idea of such reconstruction works as follows: Suppose we have a partition of our domain made up of $n+1$ points, $x_0< x_1< \dots < x_n$. We denote the values of the function at these points by $f_i = f(x_i)$ for $i=0,\dots,n$. On each interval $[x_i, x_{i+1}]$, we construct a cubic polynomial $P_i(x)$ such that $P_i(x_i) = f_i$ and $P_i(x_{i+1}) = f_{i+1}$. This imposes $2n$ conditions on the polynomials but given that we have $n$ intervals with a third order polynomial in each we need to determine $4n$ coefficients in total. To ensure smoothness, we also impose that the first and second derivatives of the polynomials match at the interior points, i.e., $P_i'(x_{i+1}) = P_{i+1}'(x_{i+1})$ and $P_i''(x_{i+1}) = P_{i+1}''(x_{i+1})$ for $i=0,\dots,n-2$. This provides $2(n-1)$ conditions, and with appropriate boundary conditions, we can uniquely determine all the coefficients of the cubic polynomials. Although such interpolation does not guarantee positivity of the solution, the numerical weights of our scheme assure this condition and thus we preserve positivity of the solution. 
    
\begin{figure}
        \centering

        % Top: 3D solution
        \begin{subfigure}{\textwidth}
            \centering
            \includegraphics[width=0.6\textwidth]{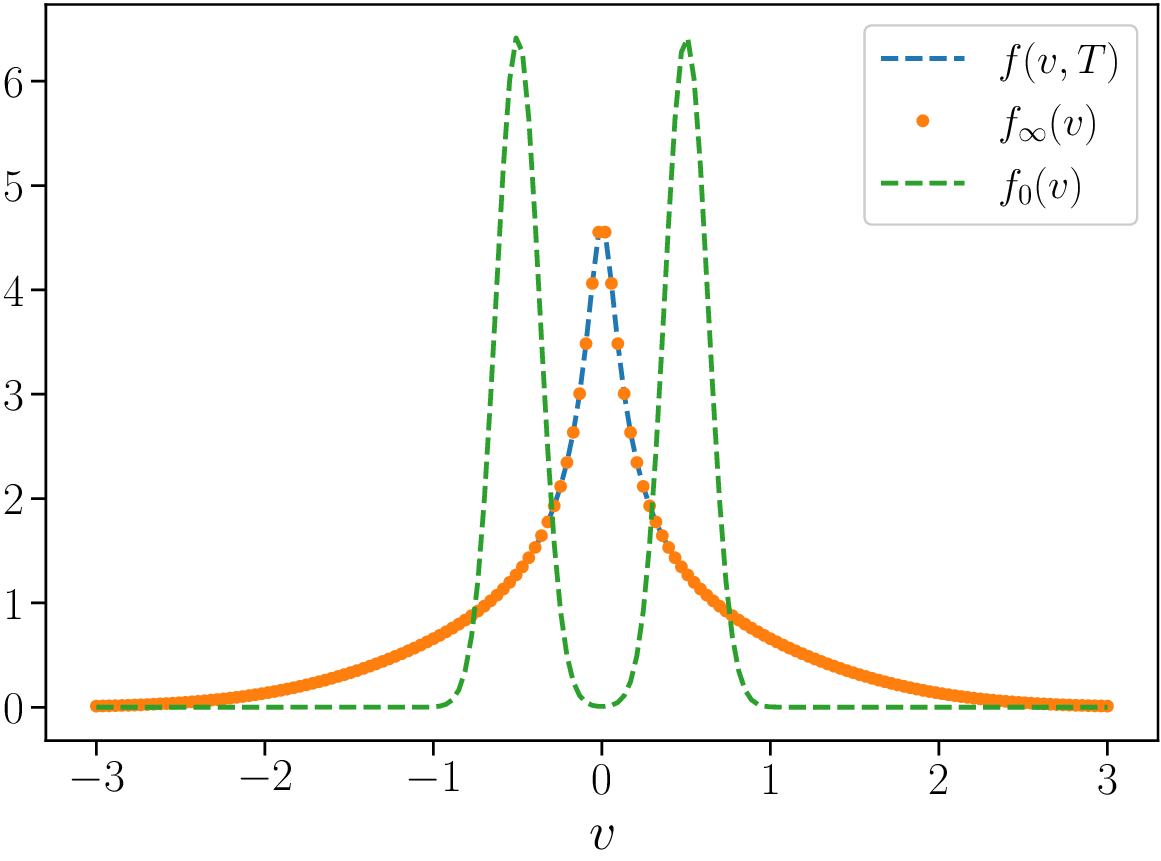}
            \caption*{}        
        \end{subfigure}

        % Bottom left: x marginal
        \begin{subfigure}{0.49\textwidth}
            \centering
            \includegraphics[width=\textwidth]{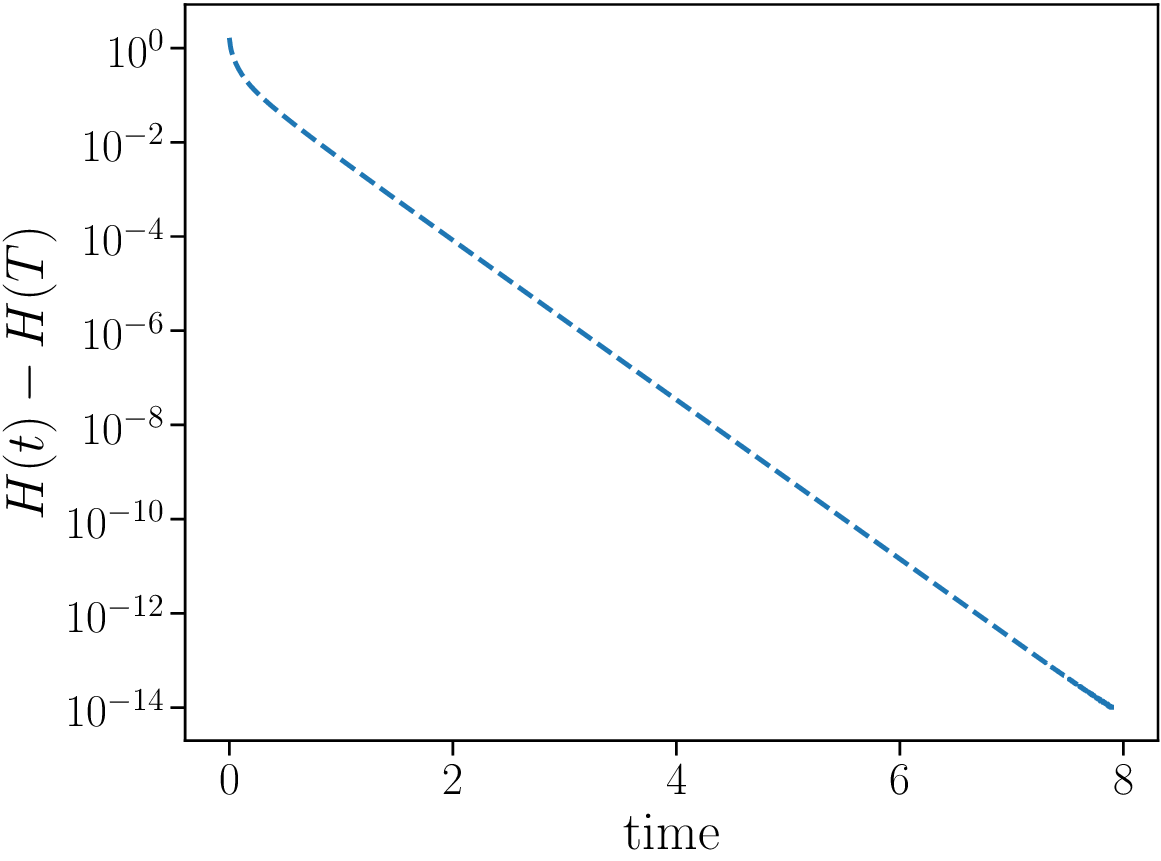}
            \caption*{}
        \end{subfigure}
        \hfill
        % Bottom right: y marginal
        \begin{subfigure}{0.49\textwidth}
            \centering
            \includegraphics[width=\textwidth]{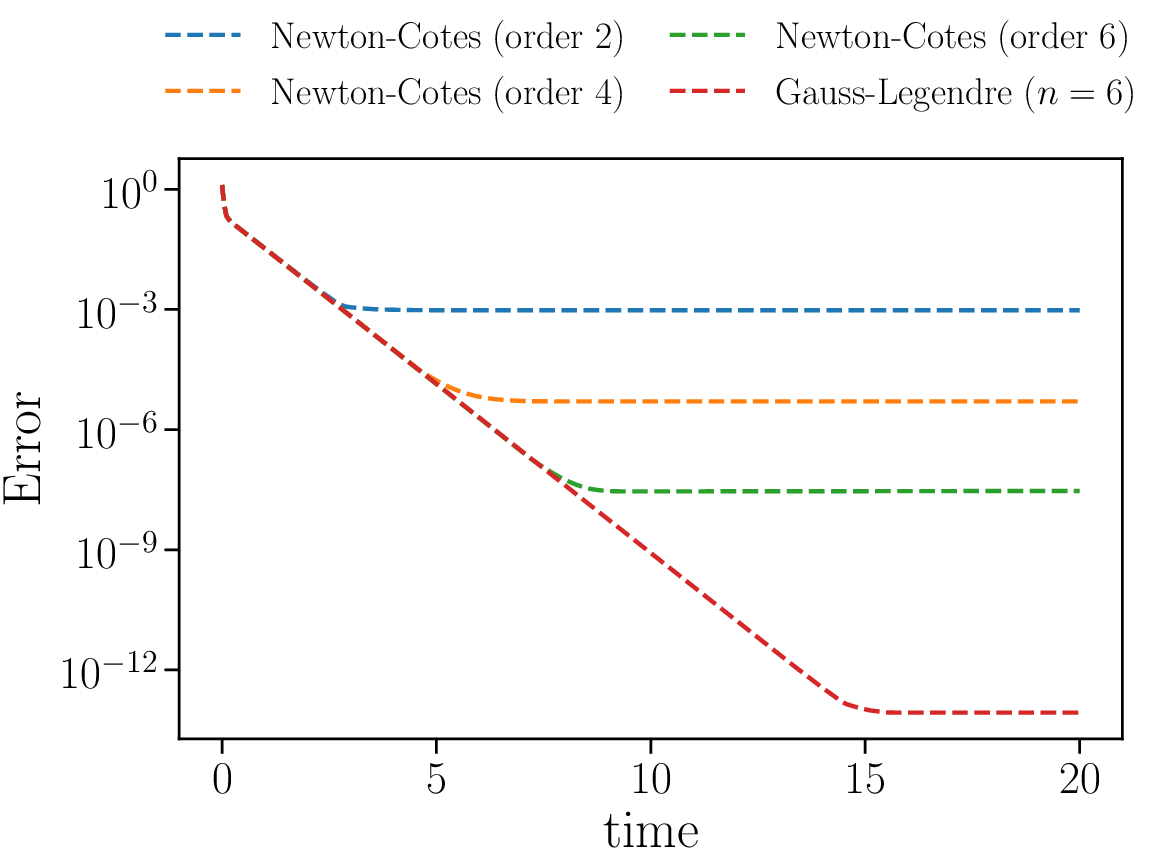}
            \caption*{}
        \end{subfigure}

        \caption{
            Numerical solution for the one dimensional setting in the subcritical regime with $\alpha=3$ and $\lambda=0.01$. We set $\Delta t = \Delta v^2/4$ up to time $T=20$ with $N_v=320$ grid points. 
            \textbf{Top:} We display the initial condition and the asymptotic numerical solution in contrast with the expected stationary solution. This shows how the scheme is able to correctly capture the aymptotic profile. \textbf{Left:} We plot the evolution of the discrete entropic functional given by the gradient flow formulation introduced in Section \ref{sect:entropy}. \textbf{Right:} We show the evolution of the $L1$-norm between the numerical and the expected stationary solution. In the regime where the solution remains smooth the scheme is able to reach machine precision accuracy. 
        }
        \label{fig:1d_subcritical}
    \end{figure}

    So in this setting instead of using a surrogate model, we directly employ the reconstructed solution for the numerical integration in the computation of the numerical weights as explained above. 
    We set $\alpha = 3$ and $\lambda = 0.01$ such that we have a subcritical mass. In Figure \ref{fig:1d_subcritical}, we show, first, the initial condition given by Equation \eqref{eq:ini_1d}, and then the asymptotic numerical and analytical solutions. We observe that such approach correctly captures the asymptotic profile of the solution. Furthermore, we look at the dissipation of the entropy defined to the full model, rather than the linearized version, introduced in Section \ref{sect:entropy}, where the function $U$, used in the gradient flow formulation \eqref{eq:GF}, adopts the following form:
    \begin{equation}
    \begin{aligned}
    U(r)={}&\Biggl[
    -\frac{1}{3\sqrt{3}}
    \arctan\left(\frac{2r-1}{\sqrt{3}}\right) +\frac{r}{3}
    \log\left(\frac{r^3}{1+r^3}\right) +\frac{1}{6}
    \log\left(r^2-r+1\right) -\frac{1}{3}\log(r+1)
    \Biggr].
    \end{aligned}
    \end{equation}
    Furthermore, we compute the evolution of the $L1$-error between the numerical and analytical solutions over time. In the regime where the solution remains smooth we can observe that the Gauss-Legendre quadrature reaches machine precision. Finally, we present the observed convergence orders for the different quadrature methods in Table \ref{table:splines_ofc}. In this case, the order of convergence of the method is given by the order of the spline interpolation employed. Nevertheless, we remark that the previos surrogate model approach may be implemented also in this subcritical regime. In this case the order of convergence of the method is shown in Table \ref{ofc:sub}. For the linearized model, we need to consider the alternative entropic functional which was employed in the previos section.
    
    \begin{table}
        \centering
        \caption{Order of convergence for the different quadrature methods
        using Explicit Euler (left) and RK4 (right), with $N_v=640$ as
        the reference solution and $N_v=80,160$ as coarse grids, for $\alpha=3$, $\sigma^2 = 1$ and $\lambda=0.01$. In this table we employed the spline reconstruction technique for the computation of the numerical weights.}
        \label{table:splines_ofc}
        \begin{tabular}{c|cccc|cccc}
            \hline
            Time (T) & \multicolumn{4}{c|}{Euler}
                    & \multicolumn{4}{c}{RK4} \\
            \cline{2-9}
            & 2 & 4 & 6 & G & 2 & 4 & 6 & G \\
            \hline
            T = 1  & 2.0657 & 2.0690 & 2.0681 & 2.0681
                & 2.0687 & 2.0703 & 2.0695 & 2.0695 \\
            T = 5  & 2.0762 & 2.1364 & 1.2837 & 1.2758
                & 2.0765 & 2.1205 & 1.2781 & 1.2678 \\
            T = 10 & 2.0761 & 3.9729 & 4.0958 & 4.0960
                & 2.0764 & 3.9728 & 4.0957 & 4.0961 \\
            T = 15 & 2.0761 & 3.9727 & 4.0956 & 4.0959
                & 2.0764 & 3.9727 & 4.0955 & 4.0959 \\
            T = 20 & 2.0761 & 3.9727 & 4.0956 & 4.0959
                & 2.0764 & 3.9727 & 4.0955 & 4.0959 \\
        \end{tabular}
    \end{table}

    \begin{table}
    \centering
    \caption{Order of convergence for the different quadrature methods using Explicit Euler (left) and RK4 (right), with $N_v=640$ as the reference solution and $N_v=80,160$ as coarse grids, for $\alpha=3$, $\sigma^2 = 1$ and $\lambda=0.01$. In this table we employed the surrogate distribution for the linearized model.}
    \label{ofc:sub}
    \begin{tabular}{c|cccc|cccc}
        \hline
        Time (T) & \multicolumn{4}{c|}{Euler} & \multicolumn{4}{c}{RK4} \\ 
        \cline{2-9}
        & 2 & 4 & 6 & G & 2 & 4 & 6 & G \\ 
        \hline
        T = 1  & 2.0093 & 2.0087 & 2.0037 & 2.0036 & 2.0665 & 1.9975 & 1.2998 & 1.9970 \\
        T = 5  & 2.0208 & 2.4971 & 2.0846 & 2.0877 & 2.0234 & 4.1910 & 2.9557 & 2.9689 \\
        T = 10 & 2.0207 & 3.9523 & 6.4917 & 10.3272 & 2.0236 & 4.3360 & 9.0255 & 17.2155 \\
        T = 15 & 2.0207 & 3.9525 & 6.4924 & 10.7517 & 2.0236 & 4.3360 & 9.0255 & 18.6482 \\
        T = 20 & 2.0207 & 3.9525 & 6.4924 & 10.7517 & 2.0236 & 4.3360 & 9.0255 & 18.6482 \\
    \end{tabular}
    \end{table}

    \subsection{Test 3: Superlinear model and the critical regime}

    In this section, we present the numerical results obtained with the hybrid scheme introduced in Section~\ref{sec:hybrid_scheme}, which combines the grid-based numerical discretization with the microscopic particle dynamics. We focus on the subcritical regime, where the analytical stationary profile cannot always be directly employed as a surrogate distribution. Before considering the hybrid approach, we first investigate the performance of the purely particle-based approximation.

    \subsubsection{Particle Dynamics}

    We recall the system of SDEs governing the particle dynamics given by Equation~\ref{eq:SDE}. We employ an Euler-Maruyama discretization, which yields
    \begin{equation}
        V_i^{n+1}
        =
        V_i^n
        -
        V_i^n
        \left(
            1+\left[{f_{\varepsilon}^{N,n}(V_i^n)}\right]^\alpha
        \right)\Delta t_n
        +
        \sqrt{\Delta t_n}\,\xi_i^n,
        \label{eq:particle-scheme}
    \end{equation}
    where $\xi_i^n$ is a standard normal random variable and $f_{\varepsilon}^{N,n}(v,t)$ denotes the empirical distribution reconstructed from the particle positions at time step $n$ as
    \begin{equation}
        f_{\varepsilon}^{N,n}(v,t)
        =
        \frac{1}{N}
        \sum_{i=1}^{N}
        \psi_{\varepsilon}(v-V_i(t)).
    \end{equation}
    Here, $\psi_{\varepsilon}(x)$ denotes the mollifier function, which we set as
    \begin{equation}
        \psi_{\varepsilon}(v)
        =
        \chi\left(|v|\leq\frac{\varepsilon}{2}\right),
        \qquad
        \varepsilon=\Delta v.
    \end{equation}
    To prevent the nonlinear drift from producing excessively large particle displacements, we introduce the following restriction on the time step:
    \begin{equation}
        \Delta t_n
        \leq
        \min_i
        \frac{1}{
            V_i^n
            \left(
                1+\left[f_{\varepsilon}^{N,n}(V_i^n)\right]^\alpha
            \right)
        }.
    \label{eq:time-step-restriction}    
    \end{equation}

\begin{figure}
        \centering
        \includegraphics[width=0.325\textwidth]{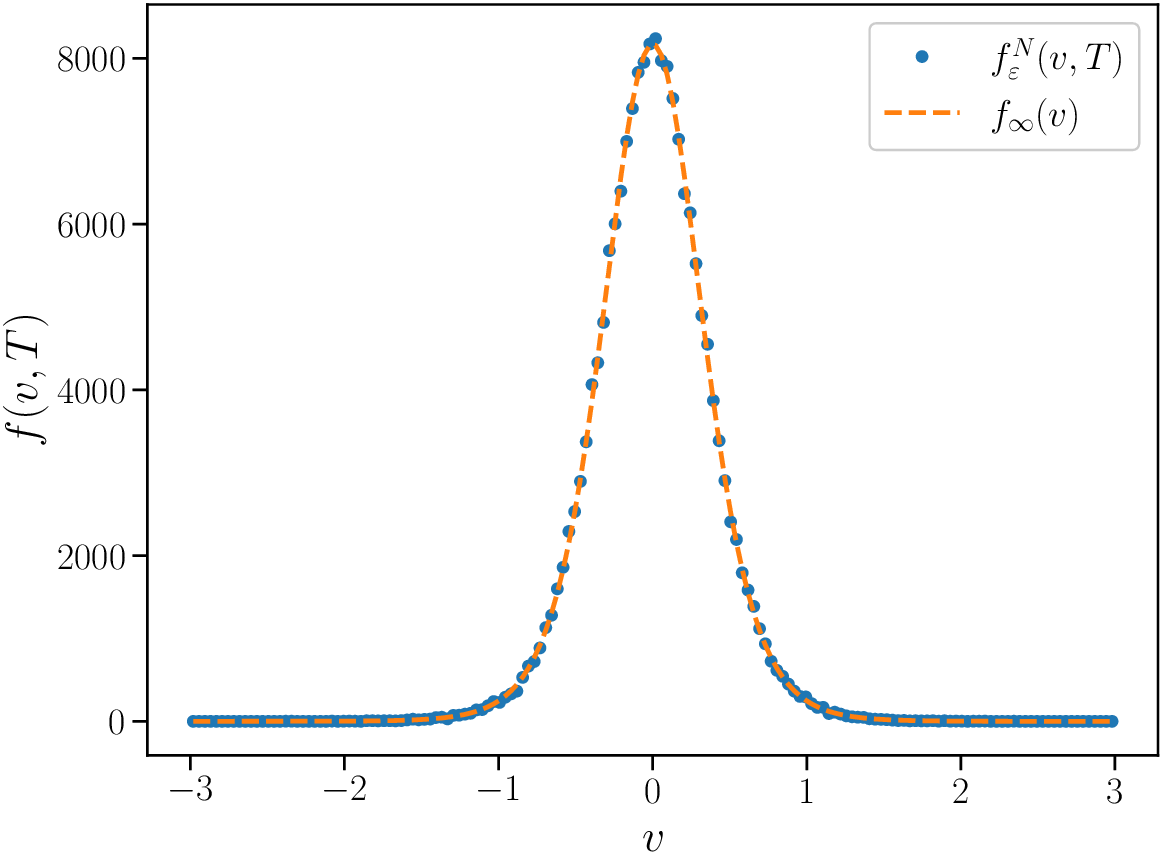}
        \includegraphics[width=0.325\textwidth]{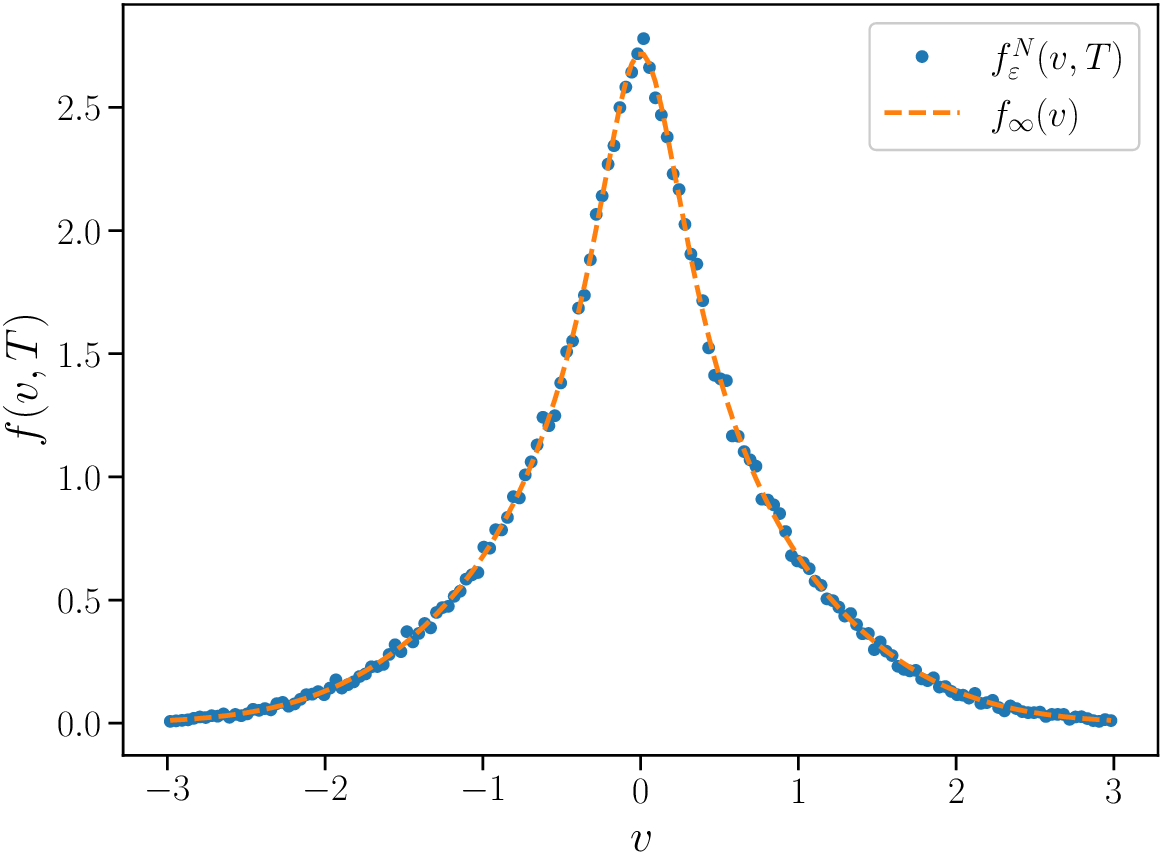}
        \includegraphics[width=0.325\textwidth]{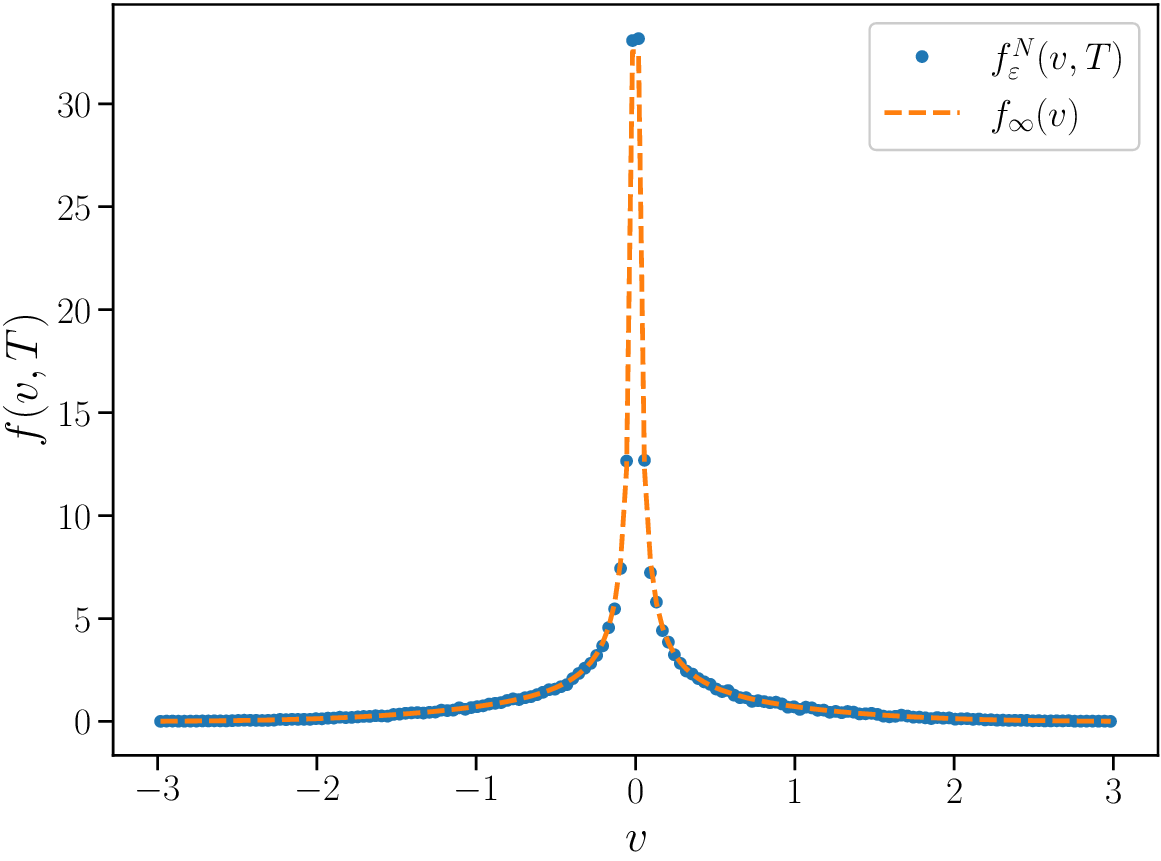}
        \caption{Particle solutions obtained with $N_p=10^5$ particles and $N_v=320$ grid points with an adaptive time step and final time $T=20$. \textbf{Left:} $\alpha=0.25$, $\lambda=0.1$. \textbf{Middle:} $\alpha=2.25$, $\lambda=0.1$. \textbf{Right:} $\alpha=2.25$, $\lambda=0$. We set $\sigma^2=1$ in all experiments.}
        \label{fig:particle_solutions}
    \end{figure}

    We first assess the particle-based approximation for different choices of the model parameters. The corresponding results are reported in Figure~\ref{fig:particle_solutions}.

    As shown in Figure~\ref{fig:particle_solutions}, the particle approximation accurately captures the main features of the corresponding analytical profiles for the different choices of $\alpha$ and $\lambda$. In particular, the method reproduces both the smooth equilibrium profiles obtained for $\lambda>0$ and the unbounded equilibrium profile corresponding to $\lambda=0$.

    \subsubsection{Hybrid Scheme}

    We now present the numerical results obtained with the hybrid approach introduced in Section~\ref{sec:hybrid_scheme}. To first assess its accuracy in a setting where a direct comparison with the analytical solution is possible, we consider $\alpha=1$ and $\lambda=0.25$, corresponding to a subcritical mass for which the analytical steady state is available. We compare the particle-only and hybrid approaches for different numbers of particles and grid points by introducing the error ratio
    \begin{equation}
        \mathbb{E}(N_p,N_v)
        =
        \frac{
            \mathbb{E}_{\mathrm{PARTICLES}}(N_p,N_v)
        }{
            \mathbb{E}_{\mathrm{HYBRID}}(N_p,N_v)
        },
    \end{equation}
    where $N_p$ and $N_v$ denote the number of particles and grid points, respectively. For both methods, the error is defined as in the previous section, namely as the $L^1$-norm of the difference between the numerical and analytical steady states. Hence, values of $\mathbb{E}(N_p,N_v)>1$ indicate that the hybrid approach provides a more accurate approximation than the particle-only method.

\begin{figure}
        \centering
        \includegraphics[width=0.65\textwidth]{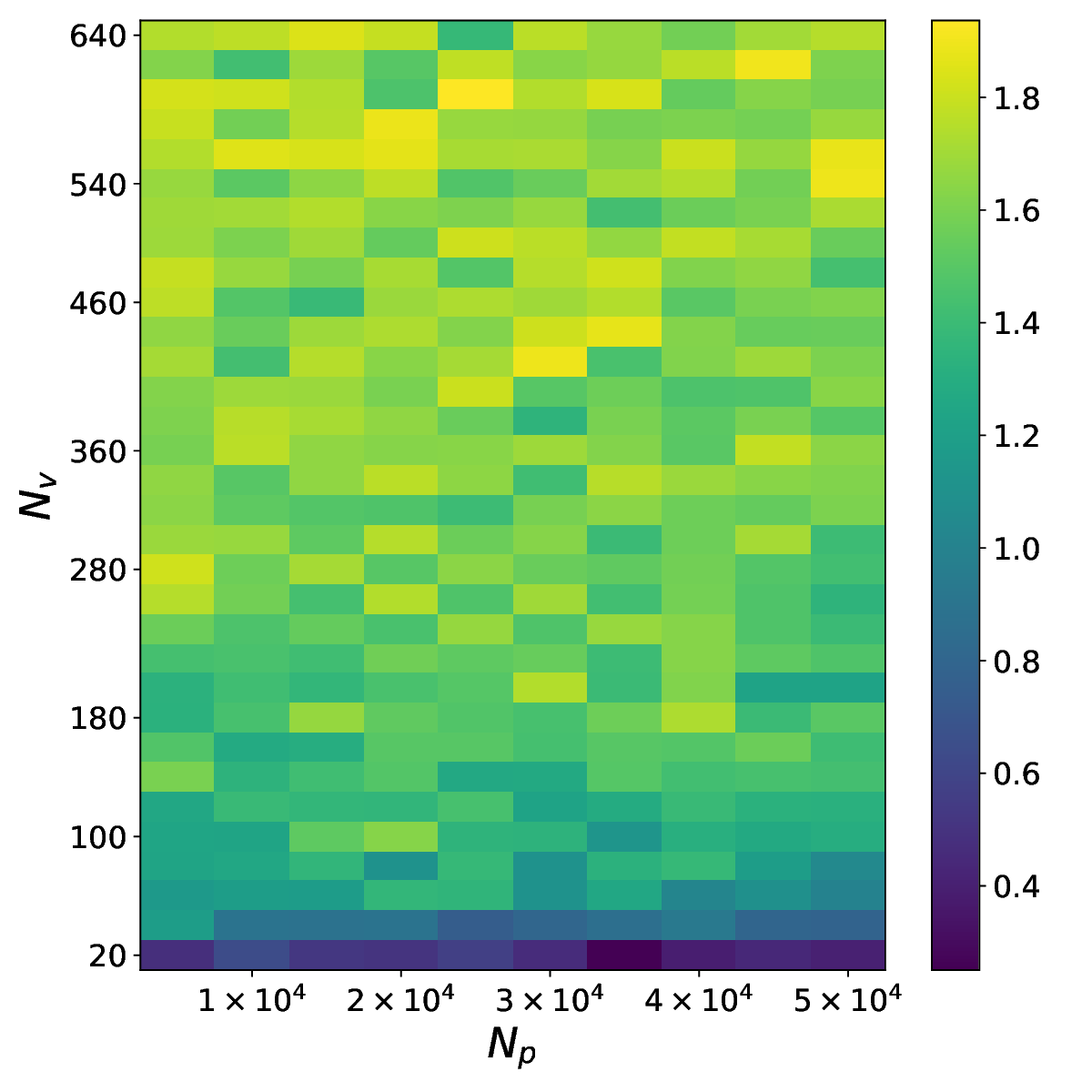}
        \caption{Heatmap of the error ratio $\mathbb{E}_{\mathrm{PARTICLES}}/\mathbb{E}_{\mathrm{HYBRID}}$ for different numbers of particles $N_p$ and grid points $N_v$. Values larger than one indicate improved accuracy of the hybrid approach over the particle-only method.}
        \label{fig:error-heatmap}
    \end{figure}

    The resulting error ratio for different combinations of $N_p$ and $N_v$ is reported in Figure~\ref{fig:error-heatmap}. This shows that the error ratio remains larger than one over the considered combinations of $N_p$ and $N_v$, indicating that the hybrid approach provides a more accurate approximation than the particle-only method for all possible configurations in the subcritical regime with $\alpha=1$ and $\lambda=0.25$.
    
\begin{figure}
        \centering
        \includegraphics[width=0.8\textwidth]{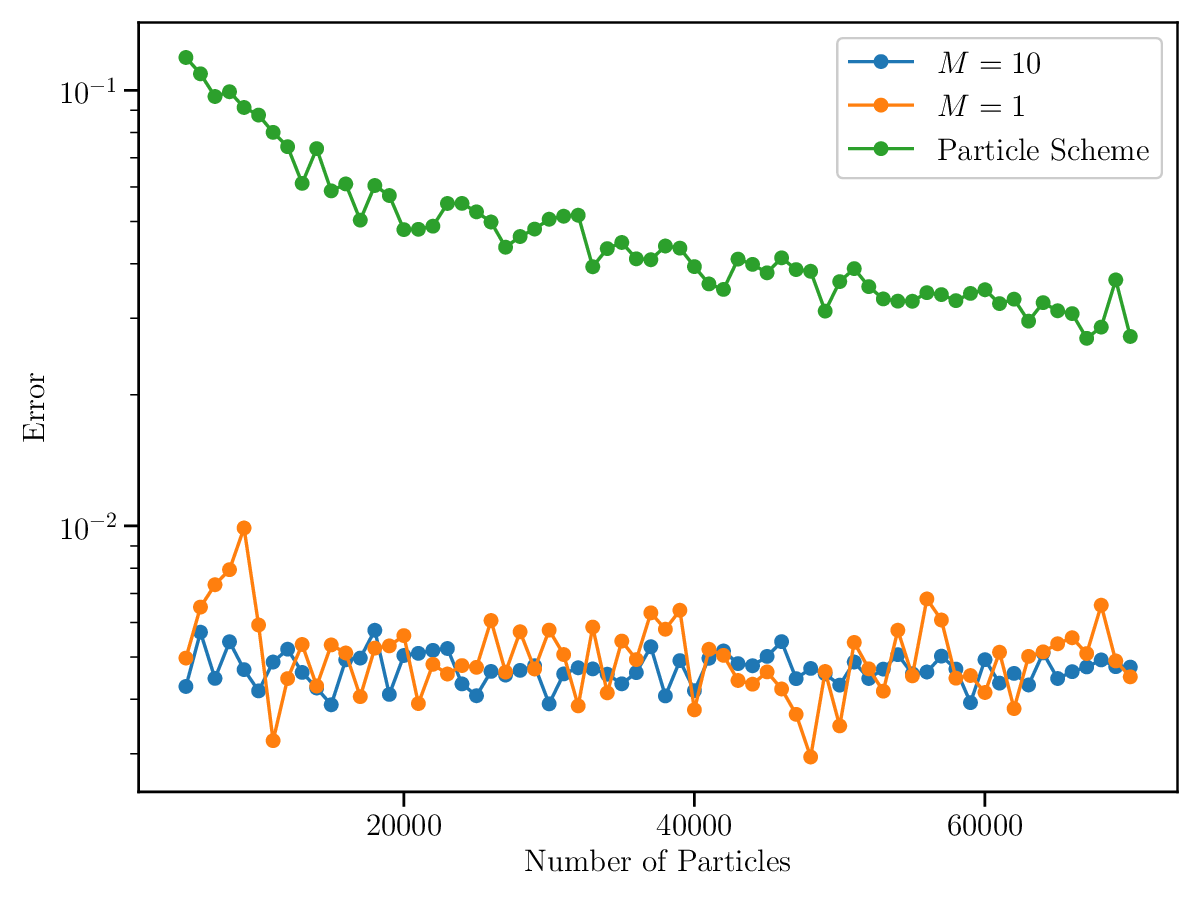}
        \caption{Error comparison between the particle-only and hybrid methods for $N_v=160$ and varying numbers of particles $N_p$, computed with respect to a reference solution. The hybrid method is shown for $M=1$ and $M=10$ independent particle realizations, with larger $M$ reducing the statistical fluctuations.}
        \label{fig:particle-error-plot}
    \end{figure}

    We next consider the more challenging case $\lambda=0$, for which the stationary profile is unbounded. In this setting, the error is computed with respect to a reference solution obtained with $N_p=10^5$ particles. To perform a consistent comparison, the number of grid points must be kept fixed. Indeed, as the grid is refined, the grid points approach the singularity more closely and therefore resolve increasingly large values of the solution. As a consequence, numerical solutions obtained using different values of $N_v$ provide different discrete representations of the unbounded profile and cannot be directly compared. We therefore fix $N_v=160$ and vary the number of particles $N_p$ for both the particle-only and hybrid approaches. The corresponding errors are reported in Figure~\ref{fig:particle-error-plot}, where the hybrid method is considered using both $M=1$ and $M=10$ independent particle realizations.
    As shown in Figure~\ref{fig:particle-error-plot}, the hybrid approach provides a smaller error than the particle-only approximation over the considered range of $N_p$. Moreover, increasing the number of independent particle realizations from $M=1$ to $M=10$ reduces the statistical fluctuations in the construction of the surrogate distribution, leading to a more accurate approximation.

\begin{figure}
        \centering
        \includegraphics[width=0.8\textwidth]{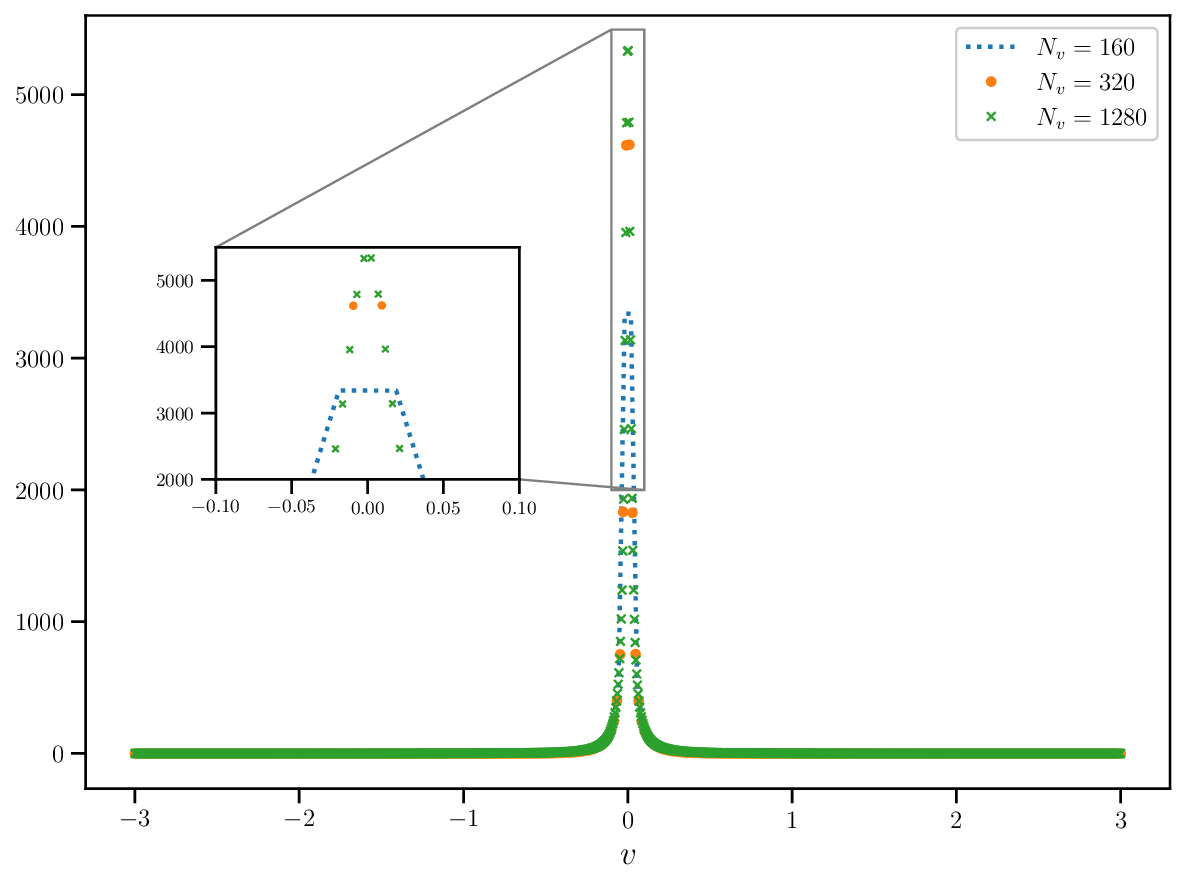}
        \caption{Numerical solutions used to estimate the order of convergence of the hybrid approach for $N_v=160$, $320$, and $1280$, with $N_p=10^5$ particles.}
        \label{fig:hybrid-order-of-convergence}
    \end{figure}

    Finally, we investigate the order of convergence of the hybrid approach for $\lambda=0$. To this end, we compute a reference solution using $N_v=1280$ grid points and compare it with numerical solutions obtained on coarser grids, with $N_v=160$ and $N_v=320$, while fixing the number of particles to $N_p=10^5$. The three numerical solutions employed in this convergence analysis are shown in Figure~\ref{fig:hybrid-order-of-convergence}.

    Figure~\ref{fig:hybrid-order-of-convergence} illustrates the numerical solutions at the three spatial resolutions used to estimate the convergence rate. Using the solution with $N_v=1280$ as the reference, the estimated order of convergence is $1.2214$, which is consistent with the first-order spatial accuracy of the underlying numerical discretization.
    Since the underlying discretization is first-order accurate in space, all numerical experiments are performed using a second-order Newton-Cotes quadrature rule for the computation of the numerical weights given that more refined integration quadratures do not provide more accurate solutions and take up more computational resources.
    
    \subsection{Test: Particle approximation of the condensate mass}

\begin{figure}
        \centering
        \begin{subfigure}[t]{0.49\textwidth}
            \centering
            \includegraphics[width=\linewidth]{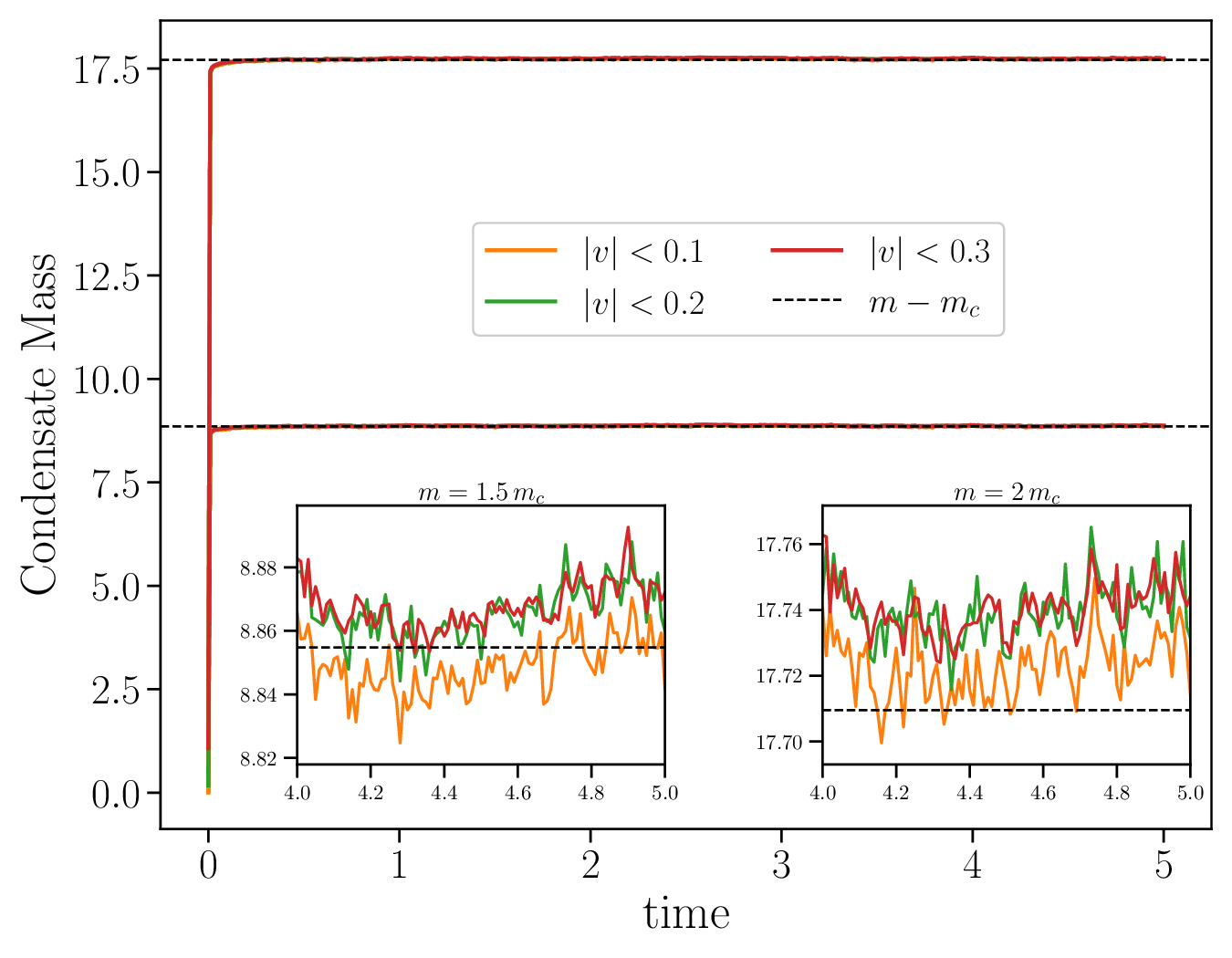}            
            \caption*{}
        \end{subfigure}
        \hfill
        \begin{subfigure}[t]{0.49\textwidth}
            \centering
            \includegraphics[width=\linewidth]{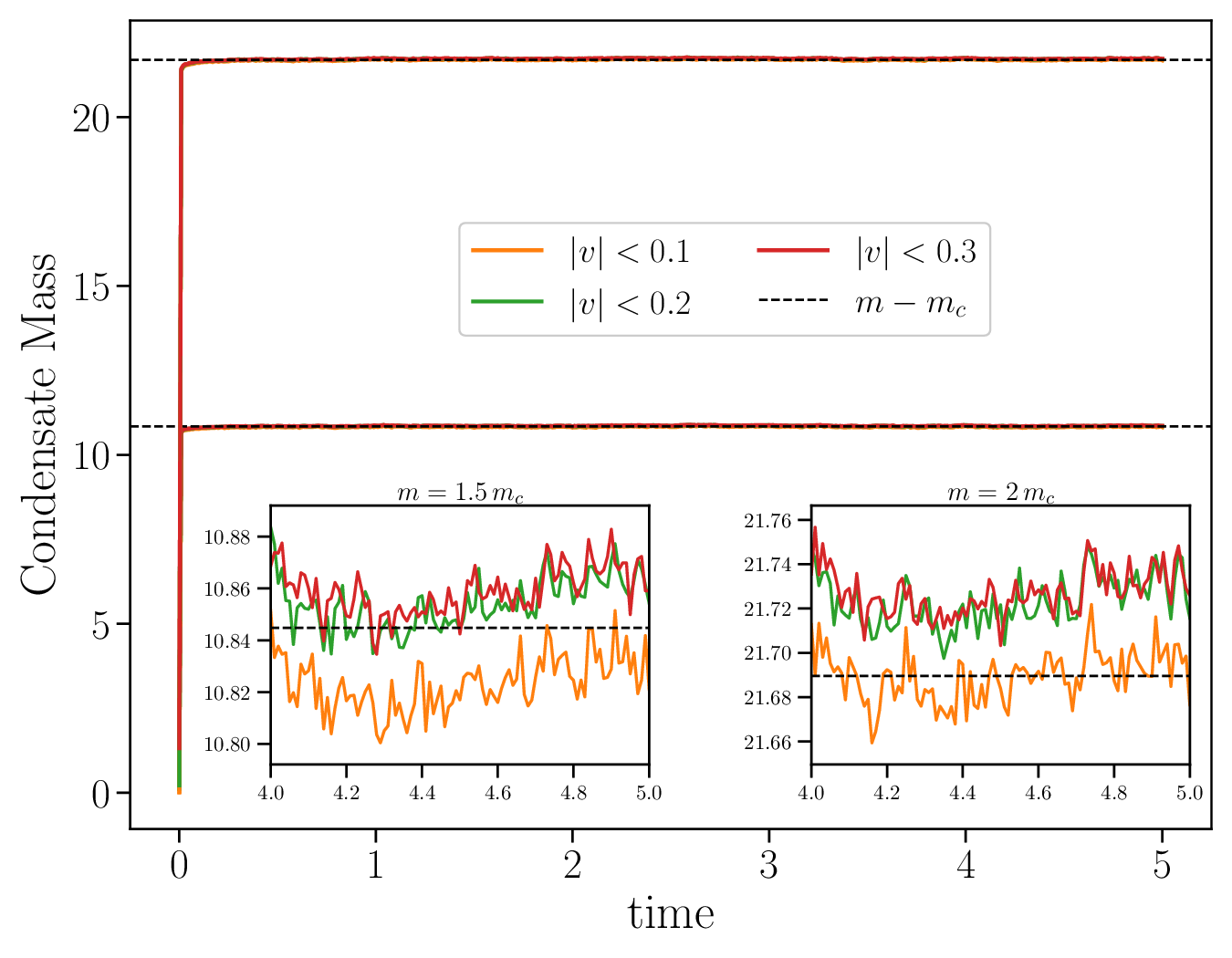}            
            \caption*{}
        \end{subfigure}
        \caption{Numerical approximation of the condensate mass in a one dimensional setting for different values of the diffusion coefficient and the initial mass of the system $m = 1.5\,m_c, 2\,m_c$ with $N_x = 500$ grid points and $N_p = 10^5$ particles. We set the time step size as $\Delta t = 10^{-5}$ and $\alpha = 2.25$ to ensure that we are working in the supercritical regime. \textbf{Left:} $\sigma^2 = 1$, \textbf{Right:} $\sigma^2 = 1.5$}
        \label{fig:condensate_mass}
    \end{figure}

    In this section we focus on estimating the condensation mass using the full particle model. In \cite{CFT}, the authors provide analytical evidence that, in the case of zero diffusion, the solution develops a condensate where the excess mass concentrates at the center. In the presence of a non negative diffusion it has been shown that the solution looses its regularity in final time but it has not been established wether the formation of the condensate occurs. The objective is thus to provide numerical evidence of this phenomenon in the case of positive diffusion where the asymptotic distribution of the system is characterized by a regular part and a singular part representing the condensate
    \begin{equation}
        \lim_{t\to +\infty}f(v,t) = f_{\infty}(v) + (m - m_c)\delta(v), \quad m > m_c
    \end{equation}
    where $f_{\infty}(v)$ represents the regular part of the solution characterized by the Bose Einstein distribution and the Dirac delta representing the formation of the condensate in $v=0$. The critical mass is given by:
    \begin{equation}
        m_c = \int_{\mathbb{R}} f_{\infty,\lambda = 0}(v)\,dv.
    \end{equation}
    The objective of the previous test focused on correctly approximating the regular profile under the different regimes. In the presence of the singularity, the Bose Einstein distribution becomes singular at $v=0$. To this end, we consider an implicit time discretization of \eqref{eq:particle-scheme}. 
    %and thus we need to resort to a particle method given that a numerical scheme will not be suitable for detecting the condensate formation. 
    %To do so we consider an implicit time discretization of the previously introduced particle scheme given by \eqref{eq:particle-scheme}. In this case the scheme reads as follows:
    %\begin{equation}
    %    V_i^{n+1}
    %    =
    %    \frac{V_i^n+\sqrt{\Delta t_n}\,\xi_i^n}{1+\Delta t\,(1+\left[{f_{\varepsilon}^{N,n+1}(V_i^{n+1})}\right]^\alpha)}.
     %   \label{eq:particle-implicit-scheme}
    %\end{equation}
    %In this way we relaxed the restriction on the time step introduced by the explicit discretization given by \eqref{eq:time_step_restriction}. 
    %Removing such restriction makes the problem computationally feasible which, in the case of the condensate formation, would otherwise render it unfeasible due to the high concentration of particles. 
    We define the condensate mass at a given radius $\delta$ as:
    \begin{equation}
        m_\delta = \int_{|v| \leq \delta} f(v)\,dv    
    \end{equation}
    which represents the mass of the condensate within a radius $\delta$ around the origin. Through the introduced method, we can track the accumulation of mass near the origin and thus approximate the condensate formation by counting the number of particles within the specified radius. In order to measure the condensate mass numerically, we compute the critical mass with a calibration run where we run the simulation with the initial mass set to the critical mass $m_c$. The condensate mass for other initial masses is then measured relative to this calibration run. In this tests we worked on the one dimensional setting and set $\alpha = 2.25$ to ensure that we are working in the supercritical regime. 
    In Figure \ref{fig:condensate_mass} we track the evolution of the condensate mass for different values of the diffusion coefficient and the initial mass of the system. We compare the results to the theoretical prediction of the critical mass and observe the formation of the condensate when the initial mass exceeds the critical value. This provides numerical evidence supporting the theoretical predictions regarding condensate formation in the presence of positive diffusion. Furthermore, all the configurations tested are shown in Table \ref{tab:condensate}.
    
    \begin{table}
    \centering
    \begin{tabular}{ccccccc}
    \toprule
    $N_x$ & $\sigma^2$ & $m/m_c$ & $m-m_c$ & $|v|<0.1$ & $|v|<0.2$ & $|v|<0.3$ \\
    \midrule
    500 & 1 & 1.5 & 8.855 & 8.849 & 8.866 & 8.868 \\
    500 & 1 & 2 & 17.709 & 17.723 & 17.740 & 17.741 \\
    500 & 1.5 & 1.5 & 10.845 & 10.824 & 10.854 & 10.859 \\
    500 & 1.5 & 2 & 21.690 & 21.690 & 21.723 & 21.727 \\
    \midrule
    1000 & 1 & 1.5 & 8.855 & 8.895 & 8.895 & 8.892 \\
    1000 & 1 & 2 & 17.709 & 17.790 & 17.790 & 17.784 \\
    1000 & 1.5 & 1.5 & 10.845 & 10.894 & 10.895 & 10.893 \\
    1000 & 1.5 & 2 & 21.690 & 21.787 & 21.790 & 21.786 \\
    \bottomrule
    \end{tabular}
    \caption{Condensate mass inside $|v|<\delta$, averaged over 5 runs and over $t\in[0,5]$, compared with the expected value of $m-m_c$. $N_x$ is the number of cells used for each experiment. All the tests were done with a one-dimensional setting and $N_p = 10^5$ particles. We set the time step size as $\Delta t = 10^{-5}$ and $\alpha = 2.25$ to ensure that we are working in the supercritical regime.}
    \label{tab:condensate}
    \end{table}

    \section*{Conclusion}
    We have developed a structure-preserving approximation for nonlinear Fokker-Planck equations. Starting from a system of interacting stochastic particles, we formally derived a mean-field limit yielding the nonlinear Fokker–Planck equation whose superlinear drift promotes concentration at the origin. For smooth positive densities, we identified the associated entropy dissipation through a gradient-flow formulation. For the one-dimensional equation obtained by freezing the drift at the Bose-Einstein equilibrium, we proved exponential relaxation in a weighted $L^2$ norm under a weighted Poincaré inequality.

    The numerical construction relies on a surrogate density to evaluate the nonlinear drift in the Chang–Cooper flux. Prescribing the equilibrium as the surrogate gives a discrete counterpart of the quadratic relative entropy dissipation for the frozen-drift equation. The experiments in one and two dimensions illustrate how the regularity of the equilibrium affects the accuracy of the scheme. For smooth profiles, higher-order quadrature improves the approximation of the stationary state. 

    We also introduced a hybrid scheme in which the particle ensemble provides a time-dependent estimate of the density entering the numerical flux, while the grid solution determines the drift of the particles. In the configurations tested, this coupling reduced the approximation error relative of the particle method. The critical-mass experiments illustrate the approach to a singular equilibrium. For masses above the critical threshold, a further question is whether the hybrid scheme can resolve the transfer of mass into a condensate after finite-time blow-up.


\begin{thebibliography}{99}
    
    \bibitem{BC}
    W. Bao, Y. Cai.
    Mathematical theory and numerical methods for Bose-Einstein condensation.
    \emph{Kinet. Relat. Mod.}, 6(1), 1--135, 2013.

    \bibitem{BMP}
    W. Bao, L. Pareschi, P. A. Markowich. Quantum kinetic theory: Modelling and numerics for Bose-Einstein condensation. In \emph{Modeling and Computational Methods for Kinetic Equations},
    P. Degond, L. Pareschi, and G. Russo (eds.),
    Birkh\"auser, Boston, pp. 287--320, 2004.

    \bibitem{BAGT}
    N. Ben-Abdallah, I. Gamba, G. Toscani. On the minimization problem of sub-linear convex functionals. \emph{Kinet. Relat. Mod.}, 4(4):857-871, 2011. 

    \bibitem{BCF}
    M. Bessemoulin-Chatard, F. Filbet. A finite volume scheme for nonlinear degenerate parabolic equations. \emph{SIAM J. Sci. Comput.}, 34:559–583, 2012. 

    \bibitem{BL}
    S. Bianchini, G. M. Leccese. Existence and blow-up for non-autonomous scalar conservation laws with viscosity. \emph{J. Math. Anal. Appl.},542:128761, 2025.

    \bibitem{BD}
    C. Buet, S. Dellacherie. On the Chang and Cooper numerical scheme applied to a linear Fokker-Planck equation. \emph{Commun. Math. Sci.}, 8(4): 1079--1090, 2010.

    \bibitem{CC}
    J. S. Chang, G. Cooper.
    A practical difference scheme for Fokker-Planck equations.
    \emph{J. Comput. Phys.}, 6(1), 1--16, 1970.

    \bibitem{CCP}
    J. A. Carrillo, K. Craig, F. S. Patacchini, A blob method for diffusion. \emph{Calc. Var.}, 58: 53, 2019.

    \bibitem{CCW}
    J. A. Carrillo, K. Craig, L. Wang, C. Wei. Primal dual methods for Wasserstein gradient flows. \emph{Found. Comput. Math.}, 22:389--443, 2022. 
    
    \bibitem{CFT}
    J. A. Carrillo, M. Di Francesco, G. Toscani. Condensation phenomena in nonlinear drift equations. \emph{Ann. Sc. Norm. Super. Cl. Sci.}, 15(special), 1--35, 2016. 

    \bibitem{CHR}
    J. A. Carrillo, K. Hopf, J. L. Rodrigo.
    On the singularity formation and relaxation to equilibrium in a
    one-dimensional Fokker-Planck model with superlinear drift.
    \emph{Adv. Math.}, 360, 106883, 2020.

    \bibitem{CHW}
    J. A. Carrillo, K. Hopf, M. T. Wolfram.
    Numerical study of Bose-Einstein condensation in the
    Kaniadakis-Quarati model for bosons.
    \emph{Kinet. Relat. Mod.}, 13(3), 507--529, 2020.

    \bibitem{CIP}
    C. Cercignani, R. Illner, M. Pulvirenti.
    \emph{The Mathematical Theory of Dilute Gases}.
    Springer, 1994.

    \bibitem{CDTZ}
    E. Calzola, G. Dimarco, G. Toscani, M. Zanella.
    Emergence of condensation patterns in kinetic equations
    for opinion dynamics.
    \emph{Phys. D}, 470(A), 134356, 2024.

    \bibitem{CFRT}
    J. A. Carrillo, M. Fornasier, J. Rosado, G. Toscani.
    Asymptotic flocking dynamics for the kinetic Cucker-Smale model.
    \emph{SIAM J. Math. Anal.}, 42(1), 218--236, 2010.

    \bibitem{CFTV}
    J. A. Carrillo, M. Fornasier, G. Toscani, F. Vecil.
    Particle, kinetic, and hydrodynamic models of swarming.
    In \emph{Mathematical Modeling of Collective Behavior in
    Socio-Economic and Life Sciences},
    Birkh\"auser, pp. 297--336, 2010.

    

    \bibitem{CHJS}
    C. Chainais-Hillairet, A. Jüngel, S. Schuchnigg. Entropy-dissipative discretization of nonlinear diffusion equations and discrete Beckner inequalities. \emph{ESAIM Math. Model. Numer. Anal.}, 50(1), 135–162, 2016. 
    

    \bibitem{FLST}
    S. Fornaro, S. Lisini, G. Savarè, G. Toscani. Measure valued solutions of sub-linear diffusion equations with a drift term. \emph{Disc. Cont. Dyn. Syst.}, 32(5): 1675-1707, 2012. 

    \bibitem{FPZ}
    J. Franceschi, L. Pareschi, M. Zanella.
    Superlinear drift in consensus-based optimization with
    condensation phenomena.
    \emph{ESAIM: Control Optim. Calc. Var.}, 32:64, 
    2026.

    \bibitem{FPTT}
    G. Furioli, A. Pulvirenti, E. Terraneo, G. Toscani.
    One-dimensional Fokker-Planck equations and functional
    inequalities for heavy-tailed densities.
    \emph{Milan J. Math.},
    90, 177--208, 2022.

    \bibitem{FPTT2}
    G. Furioli, A. Pulvirenti, E. Terraneo, G. Toscani.
    Fokker-Planck equations and $n$-dimensional
    Poincar\'e inequalities for isotropic densities.
    Preprint \texttt{arXiv:2511.12197}, 2025.

    \bibitem{G}
    F. Golse.
    The mean-field limit for the dynamics of large particle systems.
    \emph{Journ\'ees \'Equations aux D\'eriv\'ees Partielles},
    Article 9, 1--47, 2003.

    \bibitem{Guidolin}
    P. L. Guidolin, L. Sch\"utz, J. S. Ziebell, J. P. Zingano.
    Global existence results for solutions of general conservative
    advection-diffusion equations in $\mathbb{R}$.
    \emph{J. Math. Anal. Appl.},
    515(1), 126361, 2022.

    \bibitem{Guido2}
    P. L. Guidolin, L. Sch\"utz, J. S. Ziebell, J. P. Zingano. Some results concerning global existence results for solutions of general conservative advection-diffusion equations in $\mathbb{R}$.
    \emph{Proceeding Series of the Brazilian Society of
    Computational and Applied Mathematics}, 10(1), 2023.

    \bibitem{KQ}
    G. Kaniadakis, P. Quarati.
    Classical model of bosons and fermions.
    \emph{Phys. Rev. E}, 49(6), 5103--5110, 1994.

    \bibitem{LS}
    L. Neumann, C. Sparber.
    Stability of steady states in kinetic Fokker-Planck
    equations for bosons and fermions.
    \emph{Commun. Math. Sci.},
    5(4), 765--777, 2007.

    \bibitem{Larsen}
    E. W. Larsen, C. D. Levermore, G. C. Pomraning, J. G. Sanderson. Discretization methods for one-
    dimensional Fokker–Planck operators. \emph{J. Comput. Phys.}, 61(3):359--390, 1985. 

    %\bibitem{LZ}
    %N. Loy, M. Zanella.
    %Structure preserving schemes for Fokker-Planck equations
    %with nonconstant diffusion matrices.
    %\emph{Math. Comput. Simul.},
    %188, 342--362, 2021.

    \bibitem{MM}
    S. McKinley, M. Levine.
    Cubic spline interpolation.
    \emph{College of the Redwoods}, 45(1), 1049--1060, 1998.

    \bibitem{MR}
    A. Mouton and T. Rey. On deterministic numerical methods for the quantum Boltzmann-Nordheim equation. I. Spectrally accurate approximations, Bose-Einstein condensation, Fermi-Dirac saturation. \emph{J. Comput. Phys.}, 488:112197, 2023.

    \bibitem{OV}
    F. Otto, C. Villani. Generalization of an Inequality by Talagrand and Links with the Logarithmic Sobolev Inequality. \emph{J. Funct. Anal.}, 173(2):361-400, 2000. 

    \bibitem{PZ}
    L. Pareschi, M. Zanella.
    Structure preserving schemes for nonlinear Fokker-Planck
    equations and applications.
    \emph{J. Sci. Comput.},
    74(3), 1575--1600, 2018.

    \bibitem{PTTM}
    R. Pinnau, C. Totzeck, O. Tse, S. Martin.
    A consensus-based model for global optimization and
    its mean-field limit.
    \emph{Math. Mod. Meth. Appl. Sci.},
    27(1), 183--204, 2017.

    \bibitem{SG}
    H. L. Scharfetter, H. K. Gummel. Large signal analysis of a silicon Read diode oscillator. \emph{IEEE Trans. Electr. Dev.}, 16, 64–77,1969.

    \bibitem{T}
    G. Toscani.
    Finite time blow-up in Kaniadakis-Quarati model
    of Bose-Einstein particles.
    \emph{Commun. Part. Diff. Equat.},
    37(1):77--87, 2012.


    %\bibitem{TH}
    %H. Tettamanti, M. Herty.
    %A PDE-based framework for generative modeling beyond classical score-based diffusion.
    %Preprint \texttt{arXiv:2607.02349}, 2026.

    \bibitem{TZ}
    G. Toscani, M. Zanella.
    Supercritical Fokker-Planck equations for consensus dynamics:
    Large-time behaviour and weighted Nash-type inequalities.
    \emph{Ric. Mat.}, 75:405-429, 2026.

    \bibitem{Z}
    M. Zanella. Structure preserving stochastic Galerkin methods for Fokker-Planck equations with background interactions. \emph{Math. Comput. Simul.}, 168:28-47, 2020. 


    \end{thebibliography}
    \end{document}